%% file: main-arxiv.tex
\documentclass[a4paper,UKenglish,cleveref,notab,nolineno]{socg-lipics-v2021}

\hideLIPIcs  

\usepackage[dvipsnames]{xcolor}
\newtheorem{question}[theorem]{Question} 
\usepackage{import}
\usepackage{mathtools} 

\newif\ifcmnts
\cmntsfalse
\ifcmnts
\newcommand{\arnaud}[1]{\textcolor{OliveGreen}{Arnaud: #1}}
\newcommand{\niloufar}[1]{\textcolor{blue}{Niloufar: #1}}
\newcommand{\raph}[1]{\textcolor{magenta}{Raph: #1}}
\newcommand{\mrg}[1]{\textcolor{gray}{Mrg: #1}}
\else
\newcommand{\arnaud}[1]{\textcolor{OliveGreen}{}}
\newcommand{\niloufar}[1]{\textcolor{blue}{}}
\newcommand{\raph}[1]{\textcolor{magenta}{}}
\newcommand{\mrg}[1]{\textcolor{gray}{}}
\fi

\title{Universal Families of Curves and Shortest Path Embeddings on Surfaces} 

\titlerunning{Universal Families of Curves} 

\author{Marguerite Bin}{Université de Lorraine, CNRS, INRIA, LORIA, F-54000 Nancy, France}{marguerite.bin@loria.fr}{https://orcid.org/0009-0009-5924-4732}{}

\author{Niloufar Fuladi}{Computer Science Institute, Faculty of Mathematics and Physics, Charles University, Czech Republic}{nfuladi@iuuk.mff.cuni.cz}{https://orcid.org/0009-0004-5870-2504}{}

\author{Arnaud de Mesmay}{Univ Gustave Eiffel, CNRS, LIGM, F-77454 Marne-la-Vallée, France}{arnaud.de-mesmay@univ-eiffel.fr}{https://orcid.org/0000-0002-7301-3799}{Supported by the ANR-SNF project SUGAR (ANR-25-CE40-0416) (SNF Grant number 200021E\_238147)}

\author{Rapha\"{e}l Tinarrage}{Institute of Science and Technology Austria, Klosterneuburg, Austria} {raphael.tinarrage@ist.ac.at}{https://orcid.org/0000-0002-1404-1095}{}

\authorrunning{M. Bin, N. Fuladi, A. de Mesmay, R. Tinarrage} 

\Copyright{Marguerite Bin, Niloufar Fuladi, Arnaud de Mesmay, Rapha\"{e}l Tinarrage} 



\category{} 

\relatedversion{} 

\acknowledgements{We are grateful to Martin Tancer for organizing the Miniworkshop on Topological Combinatorics where this work was initiated, and to Arnon Chor, Rachel Dufau-Sansot and Hugo Parlier for helpful discussions.}

\EventEditors{John Q. Open and Joan R. Access}
\EventNoEds{2}
\EventLongTitle{42nd Conference on Very Important Topics (CVIT 2016)}
\EventShortTitle{CVIT 2016}
\EventAcronym{CVIT}
\EventYear{2016}
\EventDate{December 24--27, 2016}
\EventLocation{Little Whinging, United Kingdom}
\EventLogo{}
\SeriesVolume{42}
\ArticleNo{23}

\AtBeginDocument{%
  \hypersetup{pdfsubject={Preprint}}%
} 

\begin{document}

\maketitle

\begin{abstract}
A family of closed curves $\Gamma$ on a surface $S$ is called a universal family for pants decompositions if every homeomorphism type of pants decomposition on $S$ can be realized with curves in $\Gamma$. The study of such universal families was initiated by Fuladi, de Mesmay and Parlier and is motivated by questions in graph embeddings and joint crossing numbers but also on the geometry of Teichmüller space. Our main result shows that for a large enough genus there exists no universal family for pants decompositions where the curves additionally form a $k$-system, i.e., intersect pairwise at most $k$ times. As a direct corollary, this answers in the negative the main question studied by Hubard, Kalu\v{z}a, de Mesmay and Tancer [\emph{Discrete \& Computational Geometry}, 2017] about generalizations of F\'ary's theorem to surfaces: on a surface $S$ of large enough genus, there cannot exist a Riemannian metric with the property that every graph embeddable on $S$ can be embedded with its edges drawn as shortest paths. Without the restriction to $k$-systems, we also provide improved upper and lower bounds on the size of universal families for pants decompositions. However, whether such universal families can have size polynomial in the genus remains open.
\end{abstract}


\setcounter{tocdepth}{1}
\begingroup
   \nolinenumbers
   \fontsize{10}{11}\selectfont
   \setlength{\parskip}{4.25pt}
   \makeatletter
       \renewcommand*\l@section{\@dottedtocline{1}{0em}{2em}}
       \renewcommand*\@dotsep{3}
   \makeatother
   \renewcommand{\contentsname}{{\large Contents}}
   \makeatletter
       \section*{\contentsname}
       \vspace{-0.5em}
       \@starttoc{toc}
   \makeatother
   \linenumbers
\endgroup

\vfill
\newpage

\section{Introduction}

\subsection{Universal metrics and universal families of curves}

\subparagraph{Shortest-path embeddings}

One of the foundational results on planar graphs is F\'ary's theorem~\cite{istvan1948straight,wagner1936bemerkungen}, which states that every planar graph can be embedded in the plane with edges realized as straight lines. 
Generalizing this result to surfaces of higher genus, however, involves two choices. 
First, one must choose a metric, since there is no canonical choice, even among constant-curvature metrics. 
Second, one must decide whether to replace straight lines by geodesics---i.e., \emph{locally} shortest paths---or by \emph{globally} shortest paths.

In the geodesic case, F\'ary's theorem has been generalized by Yves Colin de Verdière~\cite{de1991comment}: for every simple graph $G$ embeddable on a surface $S$ and \emph{every} non-positively curved metric $m$ on $S$, the graph $G$ admits an embedding whose edges are geodesics with respect to $m$.
For globally shortest paths, on the other hand, an embedding is guaranteed only for a suitable choice of metric.
Specifically, the Koebe--Andreev--Thurston circle packing theorem (see, e.g., Stephenson~\cite{stephenson2005introduction}) implies that, for every graph $G$ embeddable on $S$, there exists a metric $m_G$ on $S$ for which $G$ admits an embedding whose edges are shortest paths.

The metric $m_G$, however, depends on $G$.
Hubard, Kalu\v{z}a, de Mesmay, and Tancer~\cite{hubard2017shortest} asked whether there exists a single metric $m$ on $S$ that works for all embeddable graphs; such a metric is called a \emph{universal (shortest-path) metric}.
A weaker version asks for an integer $k \geq 1$ and a metric $m$ such that every graph $G$ embeddable on $S$ can be embedded with each edge realized as a concatenation of $k$ shortest paths with respect to $m$.
We call such a metric a \emph{$k$-universal shortest-path metric}.
The case $k=1$ recovers the notion of a universal metric.

By~\cite{hubard2017shortest}, a universal metric exists for the sphere, the projective plane, the torus, and the Klein bottle.
On the other hand, a randomly chosen hyperbolic metric (with respect to a natural measure coming from Teichmüller theory) is asymptotically almost surely \emph{not} a universal shortest-path metric. 
Yet the main question remained open:

\begin{question}\label{q:main}
    Does every closed orientable surface admit a universal metric?
    More generally, does there exist a $k\geq1$ such that every closed orientable surface admits a $k$-universal metric?
\end{question}

One important motivation for studying universal metrics is to answer a conjecture of Negami~\cite{negami2001crossing} about crossing numbers of graphs.
The conjecture states that any two graphs $G_1$ and $G_2$ embeddable on a surface $S$ can be simultaneously embedded with $O(|E(G_1)||E(G_2)|)$ crossings between them, where $|E(G)|$ is the number of edges of $G$.
An affirmative answer to Question~\ref{q:main}, even in its more general form, would imply Negami's conjecture.
Indeed, if the surface has a $k$-universal metric, then both graphs can be embedded with every edge realized as a concatenation of $k$ shortest paths.
Since two shortest paths cross at most once, each pair of edges crosses at most $k^2$ times, giving at most $k^2|E(G_1)||E(G_2)|$ crossings in total.

\subparagraph{Universal families of curves} 

Fuladi, de Mesmay, and Parlier introduced in~\cite{fuladi2025universal} a pathway to attack Question~\ref{q:main} with combinatorial techniques. In order to explain it, we first introduce a few classical objects from the geometric topology of surfaces. A \emph{pair of pants}, or just \emph{pants}, is a surface homeomorphic to a sphere with $3$ boundaries. A \emph{pants decomposition} on an orientable surface $S$ of genus at least two is a family $\Gamma$ of disjoint, pairwise non-homotopic, simple closed curves such that $S$ cut along $\Gamma$ is a collection of pants. It follows from standard calculations with the Euler formula that any pants decomposition of a (closed) surface of genus $g$ consists of $3g-3$ curves and cuts the surface into $2g-2$ pants. To any pants decomposition $P$, we can associate a trivalent multigraph $G_P$ on $2g-2$ vertices corresponding to the incidences of the pants in the pants decomposition, and conversely, any such graph corresponds to a unique homeomorphism class of pants decompositions. 

We say that a family $\Gamma$ of closed curves on $S$ is a \emph{universal family for pants decompositions} if every homeomorphism class of pants decompositions can be realized by a subset of $\Gamma$.
\Cref{fig:genus_2_and_3} shows the possible decompositions in genus 2 and 3, and universal families made of respectively $4$ and $10$ curves.
The main question left open in~\cite{fuladi2025universal} concerns the minimum size of such a family:

\begin{figure}[tbp]
    \centering
	\subcaptionbox{
		Up to homeomorphism, the genus-2 orientable surface admits two pants decompositions.
        Four curves are enough to realize both of them.%
	}[1\textwidth]{%
		\includegraphics[width=.8\linewidth]{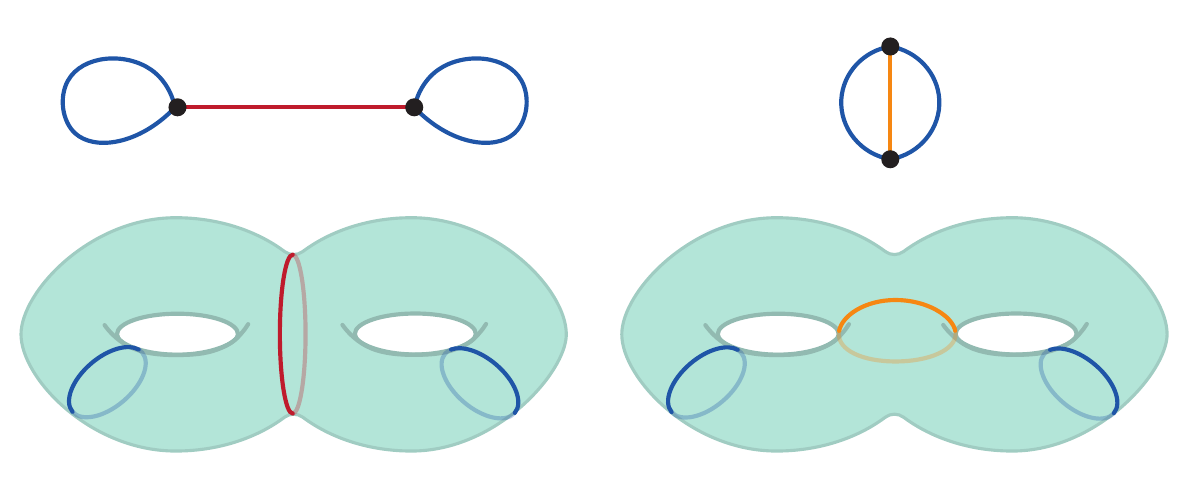}
		}
	\\\par\bigskip
    \subcaptionbox{
        Up to homeomorphism, the genus-3 orientable surface admits five pants decompositions.
        Ten curves are enough to realize all five of them.
    }[1\textwidth]{%
		\includegraphics[width=\linewidth]{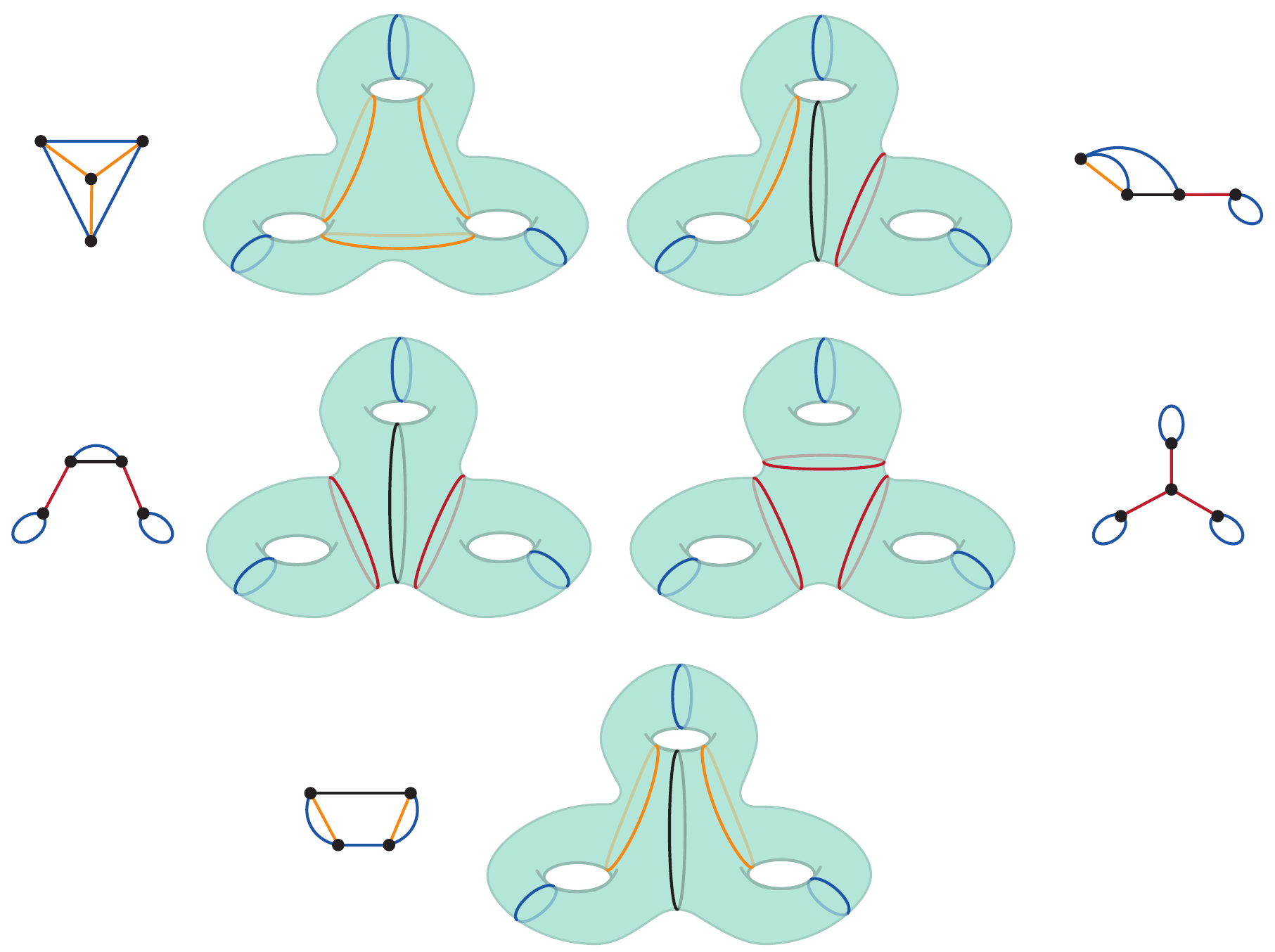}
    }
    \caption{
        Pants decompositions and their corresponding trivalent multigraphs in genus 2 and 3.
        }
    \label{fig:genus_2_and_3}
\end{figure}

\begin{question}\label{q:bounds}
    Let $\Gamma_g$ be a universal family for pants decompositions of a closed orientable surface of genus $g$.
    Must $|\Gamma_g|$ grow exponentially with $g$?
\end{question}

As pointed out in~\cite[Introduction]{fuladi2025universal}, a positive answer to Question~\ref{q:bounds} would imply a negative answer to Question~\ref{q:main}.
Indeed, for every fixed $k$, a $k$-universal metric on a surface of genus $g$ yields a universal family for pants decompositions whose size is polynomial in $g$; see \Cref{L:reduction} for a precise statement.
Our main result builds on (a strengthening of) this~reduction.%

\subsection{Contributions}

\subparagraph{Nonexistence of universal metrics}

Our main result is to answer Question~\ref{q:main} in the negative.

\begin{theorem}
    \label{th:main}
    Let $k\geq 1$. There exists $g_0(k)$ such that for any $g\geq g_0(k)$, there exists no $k$-universal shortest-path metric on the closed orientable surface of genus $g$.
\end{theorem}

Interestingly, our proof of \Cref{th:main} does not proceed exactly through the reduction to Question~\ref{q:bounds} suggested above.
In fact, we answer that question in the negative: \Cref{prop:bounds} provides universal families for pants decompositions of subexponential size.
That said, the argument would still go through if the following weaker question had a positive answer:

\begin{question}\label{q:bounds_superpolynomial}
    Let $\Gamma_g$ be a universal family for pants decompositions of a closed orientable surface of genus $g$.
    Must $|\Gamma_g|$ grow superpolynomially with $g$  (faster than every polynomial)?
\end{question}

Our techniques, however, fall short of answering Question~\ref{q:bounds_superpolynomial}, which remains open.
Instead, we exploit an additional property of the universal family produced by this reduction: any two curves in the family have a bounded number of intersections.

\subparagraph{A detour through $k$-systems}

To formalize this additional property, we use the following notion.
A \emph{$k$-system} of curves on a surface $S$ is a family $\Gamma$ of non-contractible closed curves such that no two of them are homotopic, and any two curves $\gamma_1$ and $\gamma_2$ intersect at most $k$ times. 
A recent line of work~\cite{przytycki2015arcs,greene2018curves,greene2018curvesbis,aougab2025arcs} has established that such $k$-systems have size polynomial in $g$ (where the degree of the polynomial depends on $k$).

With this terminology, \Cref{L:reduction} shows that a $k$-universal metric on a surface of genus $g$ yields a universal family for pants decompositions that is also a $16k^2$-system.
We show that no such family exists in sufficiently large genus, which immediately implies \Cref{th:main}.

\begin{theorem}[Proof p.~\pageref{proof:main2}]\label{th:main2}
    Let $k \geq 1$ be an integer, then there exists $g_0(k)$ such that for any genus $g \geq g_0(k)$, a $k$-system on an orientable surface of genus $g$ cannot be a universal family of curves for pants decompositions.
\end{theorem}

The main idea behind the proof of Theorem~\ref{th:main2} consists in exploiting the following tension. On the one hand, we show that for two types of pants decompositions $P_1$ and $P_2$ realized with curves from a universal family, the number of intersections between $P_1$ and $P_2$ should be quite large on average. This is done using Dehn-Thurston coordinates, a classical tool in geometric topology allowing one to encode multicurves based on their intersections (and twists) with a fixed pants decomposition. On the other hand, pants decompositions correspond to independent sets in the intersection graph of the curves, and realizing all pants decompositions forces this graph to have a superexponential number of independent sets. For a $k$-system, the number of intersections between curves corresponds, up to a factor of $O(k)$, to the number of edges in the intersection graph of these curves. Therefore, the constraint of curves having a large number of intersections is at odds with the constraint of having such a large number of independent sets, which leads to a contradiction. The proof relies on a delicate graph-theoretic proposition, proved using information-theoretical arguments~(Proposition~\ref{prop:entropy}).

\subparagraph{Bounds on universal families}

Another contribution of this article concerns Questions~\ref{q:bounds} and~\ref{q:bounds_superpolynomial}.
Even without imposing the $k$-system hypothesis, we improve both the upper and lower bounds on the minimal size of universal families for pants decompositions.

\begin{proposition}[Proof p.~\pageref{proof:bounds_upper} and \pageref{proof:bounds_lower}]
    \label{prop:bounds}
   Let $S$ be a closed orientable surface of genus $g$ and $\Gamma$ be a minimal-size universal family for pants decompositions. Then
    \[ 
        |\Gamma|=2^{O\bigl(\sqrt{g \log g}\bigr)}
        \qquad\textrm{and}\qquad 
        |\Gamma| = \Omega\bigl(g^2/\log^2 g\bigr).
    \]
\end{proposition}

\noindent
For comparison, the previous bounds in~\cite{fuladi2025universal} were $|\Gamma|=2^{O(g)}$ and $|\Gamma| = \Omega\bigl(g^{4/3-\varepsilon}\bigr)$.

Our upper bound $2^{O(\sqrt{g \log g})}$ comes from families $\Gamma_g$ with a specific structure: we first cut the surface along a family of $g$ curves to obtain a sphere with $2g$ holes; such a family is called a \emph{cut system}. We include these curves in $\Gamma_g$, and then add further curves on the resulting sphere. Then, any pants decomposition can be realized by using these $g$ curves and completing with $2g-3$ other curves. 
We call a universal family with this special structure a \emph{cut-system based universal family of curves for pants decompositions}. The universal families realizing the upper bounds in~\cite{fuladi2025universal} also had such a structure.
Our last result shows that any significant improvement on our bound will need to depart from this~structure.%

\begin{proposition}[Proof p.~\pageref{proof:lowerbound2}]\label{prop:lowerbound2}
    On a surface of genus $g\geq 2$, any cut-system based universal family of curves for pants decompositions has size $2^{\Omega(\sqrt{g})}$.
\end{proposition}

\subsection{Related work}

The study of universal families of curves on surfaces is also motivated by questions in Teichmüller theory and the geometry of the \emph{moduli space}, i.e., the space of hyperbolic metrics on a surface (see for example~\cite{farb2011primer} for an introduction to this area).
In a nutshell, pairs of pants are the basic building blocks in the study of hyperbolic structures on surfaces, and the length of pants decompositions can be used to bound distances in moduli space~\cite{wolpert1985weil,wolpert2008behavior}. This leads to looking for a hyperbolic metric for which the length of pants decompositions for \emph{all} possible types (up to homeomorphism) is controlled: such a hyperbolic metric could be a good candidate for a rough centerpoint of the moduli space. This is where Questions~\ref{q:bounds} and~\ref{q:bounds_superpolynomial} come in, since lower bounds on the number of curves could be transferred to lower bounds on their lengths (using upper bounds on counts of geodesics up to a certain length, à la Mirzakhani~\cite{mirzakhani2008growth}). We refer to~\cite[Introduction]{fuladi2025universal} for more details. The hypothesis of the curves forming a $k$-system does not appear prominently in this argument. Thus, while our Theorem~\ref{th:main2} does not apply directly to this, we are hopeful that our collection of results could lead to further work in this direction.

In a different direction, the study of universal families of curves sits within a broader class of problems in combinatorics and graph theory dating back at least to Rado~\cite{rado1964universal} where one looks for a universal family containing an entire class in some way. In particular, a recent line of work~\cite{bonamy2020shorter,dujmovic2021adjacency,esperet2023sparse} establishes bounds on the sizes of universal graphs containing all planar (or bounded genus) graphs of a fixed size as an (induced) subgraph. In these works however, the universal graphs are not required to share the topological structure of their representatives which makes the problems quite different to ours. Closer to our paper is a work of Gavoille and Hilaire~\cite{gavoille2023minor} about universal graphs embedded on a surface, containing as a minor all the graphs embeddable on the same surface up to a certain size. They obtain universal graphs of polynomial size, but their techniques do not seem amenable to answering our Question~\ref{q:bounds_superpolynomial} because of the strong constraints on the structure of (graphs dual to) families of curves.

\subsection{Organization of the paper}

In \Cref{sec:preliminaries}, we introduce the necessary background and prove the reduction from $k$-universal metrics to universal families.
\Cref{sec:k_systems} is dedicated to the proof of \Cref{th:main2}, from which \Cref{th:main} follows.
In \Cref{sec:upper_bound,sec:lower_bound}, respectively, we prove the upper and lower bounds of \Cref{prop:bounds}. 
The proof of \Cref{prop:lowerbound2} uses tools similar to the proof of the lower bound of Proposition~\ref{prop:bounds} and is proved in the latter section.

\section{Preliminaries}
\label{sec:preliminaries}

\subparagraph{Asymptotic notation}

This article involves multiple calculations with exponentially big quantities, and therefore we use the following notation: we write that $f(x) \gtrsim g(x)$, $f(x) \lesssim h(x)$ and $f(x) \simeq h(x)$ for asymptotic comparison up to singly-exponential factors. For example, Stirling's formula yields $g! \simeq g^g$. We use $[n]$ as a short-hand for $\{1, \ldots, n\}$.

\subparagraph{Pants decompositions}

Throughout this article, we work with compact connected orientable surfaces, possibly with boundary. By the classification of surfaces, the homeomorphism class of such a surface is fully specified by the genus $g\geq 0$ and the number of boundaries $b \geq 0$, we denote this surface by $S_{g,b}$, and we use $S_g$ as a shorthand for $S_{g,0}$. The \emph{Euler characteristic} of $S_{g,b}$ is $2-(2g+b)$, and we only consider surfaces with negative Euler characteristic. The surface $S_{0,3}$ is called a \emph{pair of pants}.

A \emph{simple closed curve} on a surface $S$ is an injective map $\gamma: \mathbb{S}^1 \rightarrow S$. Since we never consider non-simple or non-closed curves in this article, we will generally just say \emph{curve} as a shorthand for a simple closed curve. A \emph{multicurve} is a family of disjoint curves. Two curves $\gamma_1$ and $\gamma_2$ are (freely) \emph{homotopic} if there exists a continuous deformation $h$ of one into the other, i.e., such that $h(0,\cdot)=\gamma_1$ and $h(1,\cdot)=\gamma_2$. The homotopy class of a multicurve is the set of homotopy classes of its curves. A curve is \emph{contractible} if it is homotopic into an arbitrarily small neighborhood of a point. A \emph{pants decomposition} is a family of disjoint curves cutting a surface into a family of pairs of pants. Standard calculations with the Euler characteristic show that a pants decomposition is always made of $3g+b-3$ curves, cutting the surface into $2g+b-2$ pairs of pants. An \emph{arc} is an injective map $a : [0,1] \rightarrow S$ connecting two points on the boundary of $S$. When we \emph{refer} to a metric on a surface, we mean a Riemannian metric (see for example do Carmo~\cite{c-dgcs-76}).

Throughout this article, we consider pants decompositions up to homeomorphisms of the surface, and we call such a homeomorphism class the \emph{type} of the pants decomposition. This type is entirely determined by the trivalent multi-graph encoding the (self)-adjacencies of the $2g+b-2$ different pairs of pants. For a surface $S_g$, there are $\simeq g^g$ such types~\cite{bollobas1982asymptotic}. We say that a family of curves $\Gamma$ on $S_g$ is \emph{universal for pants decompositions} if every type of pants decompositions can be realized with some subset of $\Gamma$.

\subparagraph{$k$-systems}

We say that two curves $\gamma_1$ and $\gamma_2$ on a surface $S$ \emph{intersect minimally} if their number of intersections $\gamma_1 \cap \gamma_2$ is minimized over all pairs of curves $(\gamma'_1,\gamma'_2)$ homotopic to $(\gamma_1,\gamma_2)$. Throughout this article, we only consider curves intersecting minimally: this can be achieved for example by fixing a hyperbolic metric on the surface (which is possible since we restrict our attention to surfaces of negative Euler characteristic) and homotoping each curve to its unique geodesic. Then it is well-known that geodesics intersect pairwise minimally. 

Recall that a \emph{$k$-system} is a family $\Gamma$ of non-contractible and pairwise non-homotopic curves on a surface $S_g$ so that any pair of curves in $\Gamma$ intersects at most $k$ times. Following a breakthrough by Przytycki~\cite{przytycki2015arcs}, multiple works have established upper bounds on the size of $k$-systems~\cite{greene2018curves,greene2018curvesbis,aougab2025arcs}.
We will use the following result:

\begin{theorem}[{\cite[Theorem~3]{greene2018curvesbis}}]\label{th:ksystem}
    On any surface $S_g$, a $k$-system consists of $f(k)g^{k+1} \log g$ curves at most for some function $f$. In particular, for constant $k$, its size is polynomial in~$g$.
\end{theorem}

\subparagraph*{From shortest path embeddings to universal families}

The connection between universal families and shortest path embeddings of graphs on surfaces is formulated in the following lemma. The proof is similar to the one sketched in~\cite[Introduction]{fuladi2025universal}.

\begin{lemma}
    \label{L:reduction}
    For $g \geq 2$, if there exists a $k$-universal shortest-path metric on $S_g$, then there exists a universal family for pants decompositions which is also a $16k^2$-system.
\end{lemma}

\begin{proof}
    Hubard, Kalu\v{z}a, de Mesmay, and Tancer define in~\cite{hubard2017shortest}, for each pants type $T$, a graph $G_T$ as follows: starting from a realization of $T$ with $3g-3$ curves $\gamma_i$, four vertices are placed on each curve, and then each pair of pants is endowed with a constant-size triangulation so that each cycle of length $3$ bounds a triangle in the triangulation and any path connecting two vertices on distinct curves $\gamma_i$ has length at least $4$. Then the authors prove~\cite[Proposition~14]{hubard2017shortest} that any embedding of $G_T$ contains a pants decomposition of~type~$T$. 
    
    If there exists a $k$-universal shortest path metric on $S_g$, we can use it to find embeddings of all the graphs $G_T$ where edges are drawn as concatenations of $k$ shortest paths for this metric. We then consider all the curves in these graphs forming these pants decompositions, by construction each of them is made of $4k$ edges. By construction, these curves are a universal family for pants decompositions. By a standard cut and paste argument, a pair of shortest paths for a Riemannian metric intersects at most once, and thus any pair of these curves intersects at most $16k^2$ times. Therefore they form a $16k^2$-system.
\end{proof}

\section{The impossibility result for \texorpdfstring{$k$}{k}-systems}
\label{sec:k_systems}

The proof of Theorem~\ref{th:main2} can be cleanly partitioned into two arguments. The first one is of a topological nature, while the second one can be phrased entirely in terms of graph theory.

\subsection{Bounding types from intersections using Dehn-Thurston coordinates}

For a surface $S_g$ and two pants decompositions $P$ and $Q$, we denote by $I(P,Q)$ the total number of intersections between curves of $P$ and curves of $Q$. We denote by $B_P(L)$ the number of types of pants decompositions realized by pants decompositions $Q$ such that $I(P,Q) \leq L$. The main result of this section is the following.

\begin{proposition}\label{prop:dehnthurston}
    Let $P$ be a pants decomposition on $S_g$ and $L$ be an integer.
    Then 
    \[
        B_P(L) \leq \binom{L+6g-6}{6g-6}.
    \]
\end{proposition}

\begin{figure}[h]
\centering
 \graphicspath{{Pics/}}
    \def\svgwidth{0.5\textwidth}
    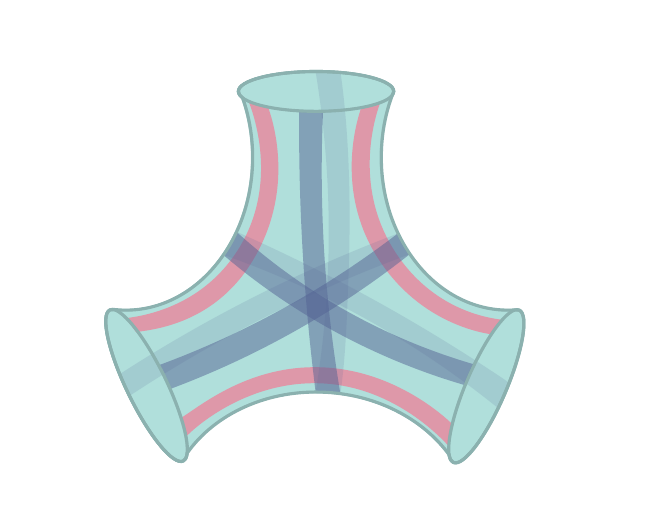
    \caption{The six allowed regions in a pair of pants.}
    \label{fig:allowed_regions}
\end{figure}

The proof relies on an encoding of the homotopy classes of multicurves via their intersections with a fixed pants decomposition $P$, called the \emph{Dehn-Thurston coordinates}, which we recall. We first choose in each pants six arcs $a_{1,2}, a_{2,3}, a_{1,3}$ and $(c_{i})_{i \in [3]}$. We thicken these six arcs into six rectangles called the \emph{allowed regions} as pictured in Figure~\ref{fig:allowed_regions}.

\begin{figure}
\centering
 \graphicspath{{Pics/}}
    \def\svgwidth{0.65\textwidth}
    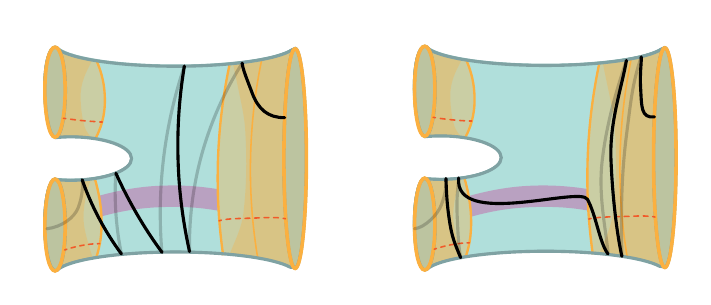
    \caption{A pants and cylinders decomposition. The figure depicts the effect of pushing a curve $\delta$ to allowed regions (the pink rectangles) on the pairs of pants. For our choice of $a_{\gamma}$ here, $|\bar{i}(\delta, a_\gamma)|=2$.
    }
    \label{fig:coordinates}
\end{figure}

Then we upgrade the pants decomposition into a pants-and-cylinders decomposition: each curve $\gamma$ in $P$ is duplicated into disjoint homotopic curves $\gamma_1$ and $\gamma_2$ so $\gamma_1$ and $\gamma_2$ cobound a small cylinder $C_\gamma$. In each cylinder, we choose an arc $a_\gamma$ connecting $\gamma_1$ and $\gamma_2$ at points not contained in the boundaries of the allowed regions. Now, for a multicurve $\delta$ on $S_g$ that intersects minimally with the curves of $P$, we can homotope the curves in $\delta$ so that each of its connected components within a pants is fully contained in one of the allowed regions. Intuitively, this has the effect of pushing any twisting in the cylinders, where it will be accounted for by the intersections with $a_\gamma$. See Figure~\ref{fig:coordinates} for an illustration.

Once a multicurve $\delta$ has been put in this position, its Dehn-Thurston coordinates are the nonnegative integers $(i(\delta, \gamma))_{\gamma \in P} \in \mathbb{N}^{3g-3}$ counting intersections with the curves of $P$ and the \emph{twist parameters} $(\bar{i}(\delta, a_\gamma))\in \mathbb{Z}^{3g-3}$, where the bar denotes that we count signed~intersections. %

\begin{proposition}
    To a homotopy class of a multicurve corresponds a unique set of Dehn-Thurston coordinates.
\end{proposition}

The classical reference for this is Fathi, Laudenbach and Poénaru~\cite[Exposé 4]{fathi1979travaux} (see~\cite{fathi2021thurston} for an English translation, or for example Luo and Stong~\cite[Proposition p.10]{luo2004dehn}).

We are now ready to prove Proposition~\ref{prop:dehnthurston}.

\begin{figure}[h]
\centering
 \graphicspath{{Pics/}}
    \def\svgwidth{0.8\textwidth}
    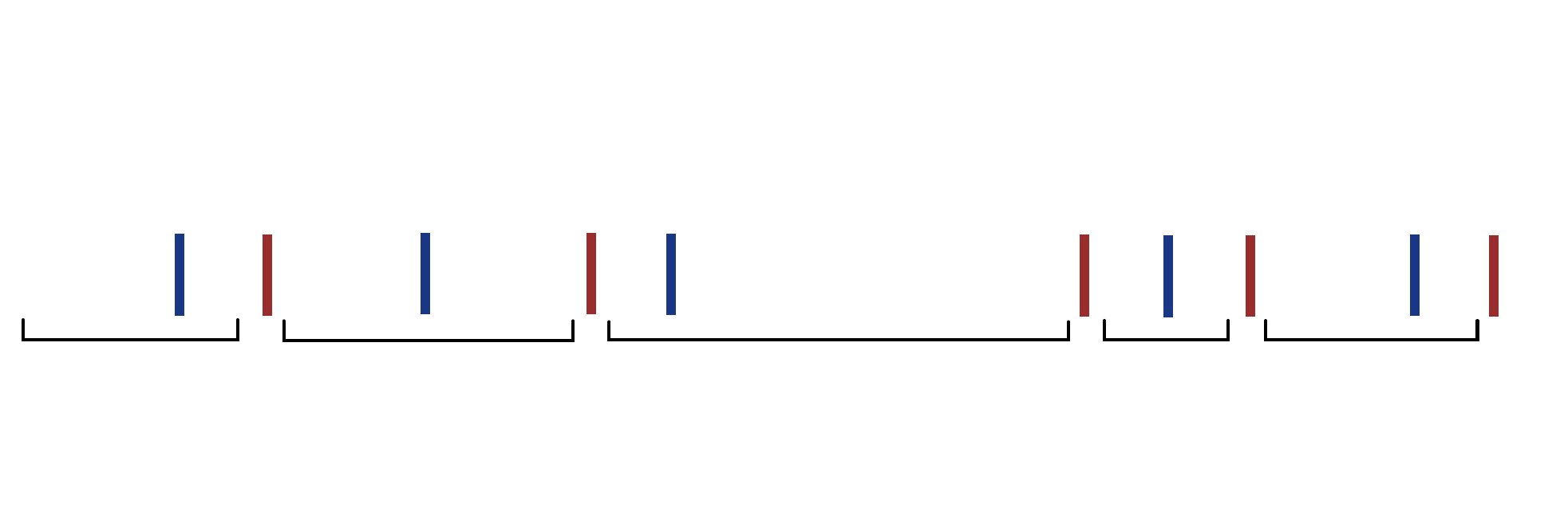
    \caption{The $6g-6$ separators: The odd (resp. even) separators are depicted by blue (resp. red) lines. The value of $m_i$ are the number of black dots in between two red separators and the values of $t_i$ are the number of black dots in between a red separator and a blue separator from left to right. Note that in the case that $m_4=0$, the value of $t_4$ is set to 1.}
    \label{fig:partitions}
\end{figure}

\begin{proof}[Proof of Proposition~\ref{prop:dehnthurston}]
We consider a pants decomposition $Q$ such that $I(P,Q) \leq L$ as a multicurve, with Dehn-Thurston coordinates $(m_j:=i(Q,\gamma_j),t_j:=\bar{i}(Q,a_{\gamma_j}))_{j \in[3g-3]}$. 

By definition, we have that $\sum m_j \leq L$. However, within a cylinder $C_j$ containing $m_j \geq 1$ arcs, the twist parameters $\bar{i}(Q,a_{\gamma_j})$ can be unbounded. But the key observation is that changing $\bar{i}(Q,a_{\gamma_j})$ into $\bar{i}(Q,a_{\gamma_j})+m_j$ does not change the homeomorphism type of $Q$: indeed, it twists each of the curves once around $C_j$, which is a homeomorphism of the surface called a Dehn twist. So since we only care about homeomorphism types, we can thus assume that each of the twist numbers $(t_j)_{j \in [3g-3]}$ is a positive integer bounded by $m_j$. 

Within a cylinder $C_j$ containing $m_j=0$ arcs, by maximality of pants decompositions, $Q$ necessarily contains a curve entirely within the cylinder, and the twist parameter is thus one.

So for a fixed partition $m=(m_1, \ldots , m_{3g-3})$ where $\sum m_j \leq L$, there are at most $\prod_{j}(m_j+1)$ possible choices of twist parameters. Overall, the total number of types of pants decompositions is therefore bounded by 
\[\sum_{\sum m_j \leq L} \prod_{j}(m_j+1).\]

This quantity can be estimated bijectively as follows. The partition of $m$ into the $m_j$ can be thought of as counting the number of ways of inserting $3g-3$ separators in the list of integers up to $L$, and there are therefore $\binom{L+3g-3}{3g-3}$ ways of doing this. From this point of view, counting the $t_j$ amounts to adding between each pair of consecutive $m_j$-separators one additional separator denoting the value of $t_j-1 \in [m_j-1]$. Conversely, from $6g-6$ separators in the list of integers up to $L$ one can recover the values of the $t_j$ from the odd-numbered separators and the values of the $m_j$ from the even-numbered separators. Figure~\ref{fig:partitions} depicts these separators. It follows that 
\[\sum_{\sum m_j \leq L} \prod_{j}(m_j+1)=\binom{L+6g-6}{6g-6}\qedhere.\]
\end{proof}

\subsection{The information-theoretical argument}

The second ingredient of the proof is the following purely graph-theoretical proposition. For two sets of vertices $A$ and $B$ in a graph $G$, we write $|E(A,B)|$ for the number of edges with the first endpoint in $A$ and the second endpoint in $B$.

\begin{proposition}
    \label{prop:entropy}
    Let $G$ be a simple graph on $N$ vertices, and let $\mathcal{F}$ be a nonempty collection of independent sets in the vertex set of $G$, each of the same cardinality $r \geq 1$. There exists a subfamily $\mathcal{L} \subseteq \mathcal{F}$ so that:
    \begin{enumerate}
        \item $|\mathcal{L}| \geq e^{-r} |\mathcal{F}|$, and
        \item $\frac{1}{|\mathcal{L}|^2} \sum_{A,B \in \mathcal{L}} |E(A,B)| \leq r \log^2(N/r)$.
    \end{enumerate}
\end{proposition}

We will apply this proposition to a family of independent sets $\mathcal{F}$ of size $\simeq r^{\Theta(r)}$, therefore, the drop in size when going to $\mathcal{L}$ in the first item is negligible. The second conclusion does not hold for $\mathcal{F}$ in general: for example if $G$ is a complete bipartite graph $K_{r^2,r^2}$, the set $\mathcal{F}$ might consist of $r^{\Theta(r)}$ independent sets spread on both sides of the bipartition, and on average there are $\Omega(r^2)$ edges between two independent sets. In that example however, one could simply choose $\mathcal{L}$ to be the independent sets on one randomly chosen side of the bipartition.

The main mechanism in the proof of Proposition~\ref{prop:entropy} is a generalization of this idea, and consists in reducing the density (as in the second item) by sampling a random element and restricting our attention to sets containing that element. This mechanism has its origins in statistical physics under the name of \emph{pinning}, and has seen many uses in combinatorics and theoretical computer science: see for example~\cite{andrea2008estimating}, \cite[Section~3.1.2]{COJAOGHLAN2018694} and~\cite[Algorithm~4.4]{raghavendra2012approximating}. The analysis of this process is a surprising (to us) application of the entropy method to prove combinatorial results; see Samotij~\cite{surveyentropy} or Galvin~\cite{galvin2014tutoriallecturesentropycounting} for an introduction to these techniques. 

Before delving into the proof, we recall some basic notions of information theory, and refer to Cover and Thomas~\cite{cover1991elements} for more background. For a discrete random variable $X$ taking values in a set of size $n$, the \emph{entropy} of $X$ denoted by $H(X)$ is the real number $-\sum_x p(x) \log p(x)$. In informal terms, it is commonly interpreted as the amount of surprise one gets when sampling an element from $X$. It satisfies $0 \leq H(X) \leq \log n$, and is such that $H(X)=0$ if $X$ is deterministic, while $H(X)=\log n$ if $X$ is uniform. For two random variables $X$ and $Y$, the \emph{conditional entropy} $H(X|Y)$ is defined analogously with conditional probabilities. The \emph{mutual information} is defined as $I(X;Y)=H(X)-H(X|Y)=H(Y)-H(Y|X)$, it represents how much one learns about $X$ by observing $Y$. Conditional versions of mutual information are defined analogously.

\begin{proof}
    To make notation simpler, we write $x$ for $\log(N/r)$. If the collection $\mathcal{F}$ already satisfies the inequality $\frac{1}{|\mathcal{F}|^2} \sum_{A,B \in \mathcal{F}} |E(A,B)| \leq r x^2$, there is nothing to prove, so we assume that this is not the case.

    We consider the following random process: we first pick an independent set $F$ uniformly at random from $\mathcal{F}$, and then sample independent vertices $(X_1, X_2, \ldots)$ with repetition uniformly at random from $F$. One can think of this process as having chosen a hidden $F$, on which we will progressively learn information by unveiling the $X_i$. Note that $X_1$ is a random vertex of $G$, but the distribution is not uniform: it is biased towards the vertices present in many of the sets in $\mathcal{F}$. Similarly, $X_{k+1}$ has a distribution biased towards the vertices present in many of the sets containing $X_1, \ldots , X_{k}$. 

     This random process is well-adapted to our problem since it is directly connected to the second property we are establishing. For a collection of sets $\mathcal{A}$, we denote by $\rho(\mathcal{A})$ the probability that two vertices uniformly sampled from two sets uniformly sampled from $\mathcal{A}$ are adjacent, then we have
        \[\rho(\mathcal{A})=\frac{1}{r^2 |\mathcal{A}|^2} \sum_{A,B \in \mathcal{A}} |E(A,B)|.\]

    Write $\mathcal{L}_0=\mathcal{F}$, and for $k \geq 1$, we define $\mathcal{L}_k \subseteq \mathcal{F}$ to be the collection of independent sets containing all of $(X_1, \ldots, X_k)$. Then $\rho(\mathcal{L}_k)$ is the probability that two vertices independently sampled from the conditional distribution on $X_{k+1}$ are adjacent.

    In order to show that some $\mathcal{L}_k$ satisfies the two needed properties of the proposition, we use information-theoretical tools. The key observation is the following:

    \begin{claim}\label{cl:mutualinformation}
        $I(X_{k+1};X_{k+2} \mid X_1, \ldots , X_k)  \geq \mathbb{E}(\rho(\mathcal{L}_k)).$
    \end{claim}
    
    Informally, the proof builds on the facts that taken separately, $X_{k+1}$ and $X_{k+2}$ follow the same law (since they are both uniform samples from the vertices of $F$), but they can be very much not independent: for instance $X_{k+1}$ and $X_{k+2}$ are never adjacent. Therefore, by sampling from $X_{k+1}$, we learn information on $X_{k+2}$ depending on the probability that two independent samples from $X_{k+1}$ (conditioned on ($X_1, \ldots, X_k$)) are adjacent: this is $\rho(\mathcal{L}_k)$. This can be formalized easily using the data processing inequality~\cite[Section~2.8]{cover1991elements}, but we provide a self-contained proof.

    \begin{claimproof}
        In order to ease notation, all the probabilistic quantities in the proof of this claim are taken conditioned on a fixed history $X_1=v_1, \ldots, X_k=v_k$ of positive probability. We write $p_u=\mathbb{P}(X_{k+1}=u)$, $q_v=\mathbb{P}(X_{k+2}=v)$ and $p_{uv}=\mathbb{P}(X_{k+1}=u,X_{k+2}=v)$. Now, 
        
        \begin{align*}
            I(X_{k+1};X_{k+2})&= H(X_{k+2}) -H(X_{k+2} \mid X_{k+1})\\
            &= H(X_{k+2})- \sum_u p_u H(X_{k+2}|X_{k+1}=u)\\
            &= -\sum_v q_v \log q_v+\sum_{u,v} p_{uv} \log \frac {p_{uv}}{p_u}\\
            &= -\sum_{u,v} p_{uv} \log q_v +\sum_{u,v} p_{uv} \log \frac {p_{uv}}{p_u}\\
            &= -\sum_{p_{uv}>0} p_{uv}\log \frac{p_uq_v}{p_{uv}}  \tag{we omit the terms where $p_{uv}=0$}\\
            & \geq -\log (\sum_{p_{uv}>0} p_uq_v),
        \end{align*}
        where we have used concavity of $\log$ in the last inequality. Now, by definition of $\rho(\mathcal{L}_k)$, since $X_{k+1}$ and $X_{k+2}$, when conditioned only on $X_1, \ldots, X_k$, follow the same law, and since $p_{uv}>0$ only when $u$ and $v$ are nonadjacent (since they belong to an independent set $F$), we have that $\sum_{p_{uv}>0} p_uq_v\leq 1- \rho(\mathcal{L}_k)$. Finally, applying $-\log(1-x) \geq x$ and averaging over all histories $(v_1, \ldots, v_k)$, we obtain $I(X_{k+1};X_{k+2} \mid X_1, \ldots, X_k) \geq \mathbb{E}(\rho(\mathcal{L}_k))$.
    \end{claimproof}

    It follows from Claim~\ref{cl:mutualinformation} that, each time we unveil some $X_k$, the conditional entropy diminishes by at least $\mathbb{E}(\rho(\mathcal{L}_k))$, i.e., if we write $h_k=H(X_{k+1} | X_1, \ldots, X_{k})$, we have $h_{k}-h_{k+1} \geq \mathbb{E}(\rho(\mathcal{L}_k))$. But for any $k$, we have $\log r \leq h_k \leq \log(N)$: the upper bound is because there are at most $N$ possible vertices to choose from, and the lower bound is because even when $F$ is fully unveiled, one still samples from each of the $r$ vertices uniformly at random. Therefore,
    \[ \sum_{k\geq0} \mathbb{E}(\rho(\mathcal{L}_k)) \leq \log(N/r)=x.\]
    
    We stop the random process at the first time $\tau$ that we obtain a $\mathcal{L}_\tau$ that satisfies $\rho(\mathcal{L}_\tau) \leq x^2/r$ (and thus $\mathcal{L}_\tau$ satisfies the second property of the proposition). By the previous inequality, $\mathbb{E}(\tau) \leq r/x$ and thus $\tau$ is finite almost surely. 
        
    In order to control the size of the sets $\mathcal{L}_k$, we investigate how the entropy of $F$ evolves throughout the process. Since $F$ was sampled uniformly, we have that $H(F)=\log |\mathcal{F}|$. For a fixed history $S_k=(X_1=v_1, \ldots, X_k=v_k)$ happening with positive probability, we also have that $H(F \mid S_k)=\log |\mathcal{L}_k|$: indeed, once conditioned on $S_k$, $F$ is sampled uniformly from $\mathcal{L}_k$. Similarly, $H(F \mid X_{k+1},S_k)=\mathbb{E}(\log |\mathcal{L}_{k+1}| \mid S_k)$.
    
    Furthermore, we have that
    
    \[I(F;X_{k+1} \mid S_k)=H(X_{k+1} \mid S_k) - H(X_{k+1} \mid F, S_k)\leq \log N- \log r = x,
    \]
    since the first entropy is always bounded by $\log N$, and once $F$ is known, $X_i$ is just the uniform distribution on it.
    
    Therefore, we can estimate the loss in size at each step as:
    \[\mathbb{E}\left[\log \left(\frac{|\mathcal{L}_{k}|}{|\mathcal{L}_{k+1}|}\right)\mid S_k\right]=H(F \mid S_{k})-H(F \mid X_{k+1},S_{k})=I(F;X_{k+1} \mid S_k) \leq x. \]
    
    Now,
    \begin{align*}
       \mathbb{E}\left(\log \frac{|\mathcal{F}|}{|\mathcal{L}_\tau|}\right)&=\sum_{k\geq 0} \mathbb{E}[1_{\tau > k}\log \left(\frac{|\mathcal{L}_{k}|}{|\mathcal{L}_{k+1}|}\right)]&\\
       &\leq x \sum_{k\geq 0} \mathbb{P}(\tau>k),
    \end{align*}
    by applying the previous equation to each history $S_k$ and because the event $\tau>k$ only depends on $X_1, \ldots, X_k$. Therefore, $\mathbb{E}\left(\log \frac{|\mathcal{F}|}{|\mathcal{L}_\tau|}\right)\leq x \mathbb{E}(\tau) \leq r$.
    
    Now, applying Jensen's inequality, we get $\mathbb{E}(|\mathcal{L}_\tau|)\geq e^{-r} |\mathcal{F}|$, which is the first property we need in expectation. It follows that $\mathcal{L}_\tau$ satisfies the first property in expectation and the second almost surely, and thus at least one such set also satisfies them both.
\end{proof}

\subsection{Proof of Theorem~\ref{th:main2}}

We now have all the tools to prove Theorem~\ref{th:main2}.

\begin{proof}[Proof of Theorem~\ref{th:main2}]
    \phantomsection
    \label{proof:main2}
    
    Let us assume for contradiction that there exists a $k$-system $\Gamma$ which is universal for pants decompositions on a surface $S_g$. For each type of pants decomposition $T$, we consider a subfamily of curves $\Gamma_T \subseteq \Gamma$ which realizes this type. Then we consider a graph $G$ which is the intersection graph of the curves in $\Gamma$: its vertices are the set of curves in $\Gamma$ and there is an edge between two vertices when the two corresponding curves intersect. Note that an independent set of size $3g-3$ in $G$ is exactly a pants decomposition of $S_g$. Any information about the type of this pants decomposition is invisible in this graph-theoretical formulation, but this is where Proposition~\ref{prop:dehnthurston} will come to the rescue.

    We denote by $\mathcal{F}$ the independent sets of $G$ of size $3g-3$ corresponding to the families $\Gamma_T$, there are $\simeq g^g$ of them. We apply Proposition~\ref{prop:entropy} with $r=3g-3$ to this family, obtaining a family $\mathcal{L}$ which is also of size $\simeq g^g$ by the first property of Proposition~\ref{prop:entropy}.

    By Theorem~\ref{th:ksystem}, the number of curves in $\Gamma$ and thus the number of vertices $N$ in $G$ is bounded by $O_k(g^{k+1}\log g)$. By the second property of Proposition~\ref{prop:entropy}, a pair of independent sets $A,B$ chosen uniformly at random in $\mathcal{L}$ satisfies $|E(A,B)| \leq r \log^2(N/r) =O_k(g \log^2(g))$. It follows that one of these independent sets $P_0$ satisfies that $|E(P_0,B)| = O_k(g \log^2(g))$ for $B$ chosen uniformly at random in $\mathcal{L}$. Thus, by Markov's inequality, there is a subset $\mathcal{L}'$ of $\mathcal{L}$ of at least half the size of $\mathcal{L}$ such that $|E(P_0,Q)| =O_k(g \log^2(g))$ for any $Q$ in $\mathcal{L}'$.

    Since $\Gamma$ is a $k$-system, pairs of curves in $\Gamma$ intersect at most $k$ times, and therefore for two pants decompositions $P$ and $Q$ made of curves in $\Gamma$, $I(P,Q) \leq k |E(P,Q)|$. Therefore, we have that for any $Q$ in $\mathcal{L}'$, $|I(P_0,Q)| = O_k(g \log^2(g))$.

    By Proposition~\ref{prop:dehnthurston}, we have that $|\mathcal{L}'| \leq \binom{L+6g-6}{6g-6}$ where $L=O_k(g \log^2(g))$. Since $\binom{n}{k}\leq (en/k)^k$, we obtain that \[\binom{L+6g-6}{6g-6}\lesssim \left(\frac{O_k(g \log^2g)}{g}\right)^{6g} \lesssim \exp(O_k(g \log \log g)).\]

    But $|\mathcal{L}'| \simeq |\mathcal{L}| \simeq |\mathcal{F}| \simeq g^g$, and thus we reach a contradiction for constant $k$ and large enough $g$.
\end{proof}

\begin{remark}
    From this proof, one sees that one could derive stronger bounds if one were provided a bound on the function $f(k)$ of Theorem~\ref{th:ksystem}, allowing one to also exclude universal $k$-systems for $k$ slowly growing with $g$. However, the function $f(k)$ in Theorem~\ref{th:ksystem} is not explicit in Greene~\cite{greene2018curvesbis}, and neither is its analogue in the result of Przytycki~\cite{przytycki2015arcs}. 
\end{remark}

\section{A subexponential universal family}
\label{sec:upper_bound}

In this section we prove the upper bound in
Proposition~\ref{prop:bounds}. 

\subparagraph*{The previous construction.} Recall that a cut system on a surface $S$ of genus $g$ is a set of $g$ disjoint curves whose
complement, after cutting, is a sphere with $2g$ boundary
components. For $P$ a pants decomposition corresponding to a trivalent graph $G_P$ on $2g-2$ vertices, one can partition the edges of $G_P$ into a spanning tree $T_P$ and the remaining edges $R_P$: since the spanning tree corresponds to a planar connected surface, the $g$ remaining edges correspond to a cut system $C \subset P$. Cutting the surface along the cut system amounts to cutting each edge in $R_P$ in two, giving two degree-one vertices. Therefore, for any pants decomposition $P$ and a cut system $C \subset P$, cutting along $C$ yields a trivalent tree with $2g$ leaves, which we also denote (by a slight abuse of notation) by $T_P$. Each internal edge in this tree corresponds to a curve of $P$, which can be seen to live on the sphere $S_{0,2g}$ obtained by cutting $S$ along $C$. Thus, in order to find a family realizing all pants decompositions, it suffices to fix one cut system, and then find a family of curves on $S_{0,2g}$ that can represent all the internal edges of a trivalent tree $T_P$, for every possible choice of $T_P$.

\begin{figure}[ht]
\centering
 \graphicspath{{Pics/}}
    \def\svgwidth{\textwidth}
    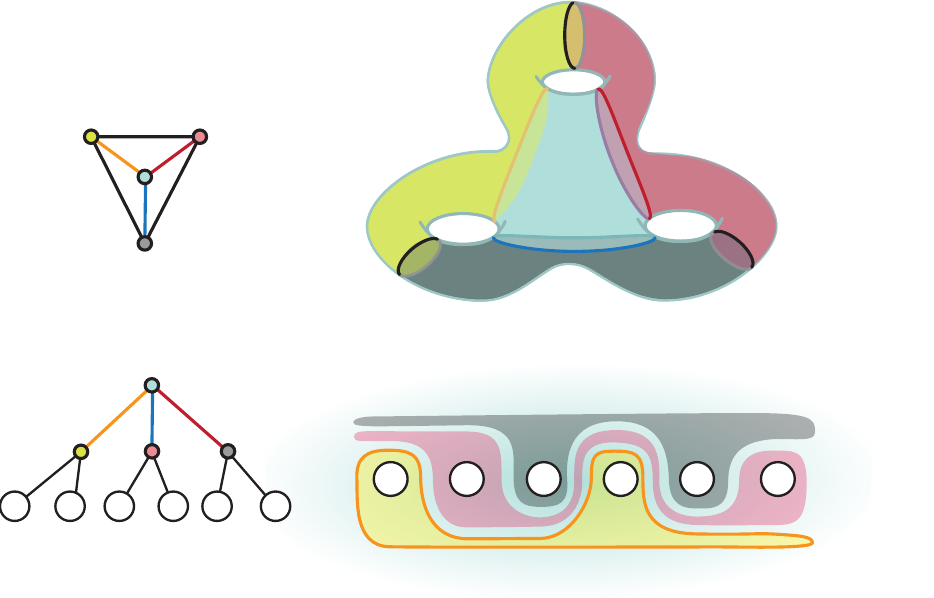
    \caption{A pants decomposition $P$ on a surface of genus $3$, its tree $T_P$ and curves on $S_{0,6}$ representing the internal edges of $T_P$. For instance, the word associated to $ry$ is $AMBABM$, leading to the curve enclosing the pink area. Gluing back boundaries 1-2, 3-4 and 5-6 recovers $P$.}
    \label{fig:previous-bound}
\end{figure}

The upper-bound construction of
\cite{fuladi2025universal} finds and encodes such curves on the punctured sphere as follows. Arrange the $n=2g$ boundary components along a line, as small
circles around points $p_1,\ldots,p_n$. Their left-to-right order
is the \emph{geometric order}, fixed throughout. Then, a word $w\in\{A,M,B\}^n$ specifies the homotopy class of a
curve $\gamma(w)$ as follows: at position $i$, its enclosing strip passes
above the boundary component if $w_i=A$, contains it if $w_i=M$,
and passes below it if $w_i=B$, see Figure~\ref{fig:previous-bound}. There are $2^{O(g)}$ such words, and~\cite{fuladi2025universal} show that the corresponding curves can be used to realize all possible trivalent trees, in the sense described above. Our construction uses the same encoding of curves, but relies on a smaller set of words, which is obtained by using the fact that there is some (but not much!) flexibility in choosing how to map a leaf of the tree $T_P$ to a boundary $p_i$.

\subparagraph*{Our construction.} When a trivalent tree $T_P$ comes from a pants decomposition $P$ and a cut system $C$, its leaves carry a
perfect matching: matched leaves are the two ends of an edge of $C$, 
cut open to produce $T_P$. When attempting to realize a tree $T_P$ with curves, any mapping between the leaves and the points $p_i$ must respect this matching. On our punctured sphere, we fix the geometric order to be of the form $p_1^+,\ldots,p_g^+,p_1^-,\ldots,p_g^-$, where $p_i^+$ is glued to $p_i^-$.

For a tree $T_P$, we choose a plane embedding of $T_P$, root $T_P$ at an internal vertex, and
read its leaves in their planar order $\ell_1,\ldots,\ell_n$.
We call this the \emph{tree order}. We define a \emph{labeling}, which assigns the leaves of $T_P$ to punctures $p_i^+$ or $p_i^-$ as follows: we fix some integer $k$ and
we divide the leaves in tree order into consecutive blocks of
size at most $k$. Each pair of leaves matched by $C$ determines a \emph{pair $(a,b)$
of block indices}, with $a\leq b$. We then sort the matched
pairs lexicographically by $(a,b)$ and assign the labels
$p_i^+$ and $p_i^-$ to the endpoints of the $i$th pair.
This preserves the matching while ensuring that the block
indices of the positive leaves are nondecreasing, and those
of the negative leaves are nondecreasing within each group
with the same first block index. 

For every internal edge $e$,
the leaves on the side away from the root form an interval $I_e$ in
the tree order. An interval $I$ therefore determines a word
$w^*_{I}$: write $A$ on leaves before $I$, $M$ on leaves in $I$,
and $B$ on leaves after $I$. Then, using the labeling described in the previous paragraph, we can read these letters in the
\emph{geometric} order, defining a word $w_I$. The curves corresponding to the words $w_{I_e}$, for $e$ an internal edge of the tree, plus the curves in $C$, realize the pants decomposition $P$: it suffices to draw them disjointly on the punctured sphere $S_{0,2g}$, and by construction they have the correct combinatorics. 

To exploit our choice of labeling, we introduce the notion of a
\emph{template}: a word in $\{A,M,B,*\}^n$, where each
wildcard $*$ can be replaced independently by any of
$A$, $M$, or $B$. The key observation is
that, in tree order, the leaves corresponding to an
internal edge form an interval, so the associated word
has the form $A\cdots A M\cdots M B\cdots B$.
Only the two blocks containing the endpoints of this
interval may have mixed symbols; they will be replaced with wildcards. Then this simple form will still be (quite) simple in the geometric order. This is illustrated in the following example. 

\begin{figure}
\centering
 \graphicspath{{Pics/}}
    \def\svgwidth{\textwidth}
    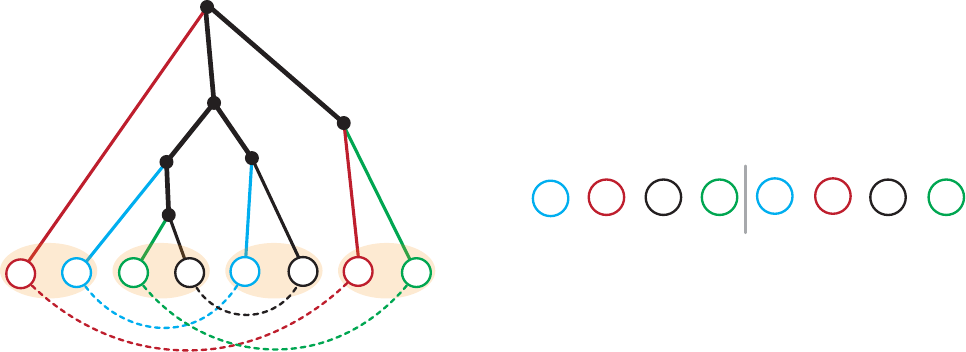
    \caption{Left: a rooted trivalent tree encoding a pants decomposition. The colored edges correspond to the curves in the cut system and dotted segments represent the matching. Right: the boundaries on the sphere, and a curve corresponding to the edge $e$ on the left picture, which separates the leaves $2,3,4,5,6$ from the tree. Its word is $MAMMMBMB$.}
    \label{fig:boundaries}
\end{figure}

\begin{example}
    Take $g=4$ and the tree pictured in Figure~\ref{fig:boundaries}. We partition the tree order $1,\ldots,8$ into blocks
    $B_1=\{1,2\}$, $B_2=\{3,4\}$, $B_3=\{5,6\}$ and
    $B_4=\{7,8\}$, and suppose that the matched pairs are $(1,7),(2,5),(3,8),(4,6)$.
    Their block-index pairs are $b_{(1,7)}=(1,4), b_{(2,5)}=(1,3),b_{(3,8)}=(2,4),b_{(4,6)}=(2,3)$.
    Sorting these lexicographically gives the order $b_{(2,5)}<b_{(1,7)}<b_{(4,6)}< b_{(3,8)}$. We assign these pairs the labels
    $1,2,3,4$, respectively; thus
    \[
    \begin{array}{c|cccc|cccc}
    \text{geometric order}&p_1^+&p_2^+&p_3^+&p_4^+
                           &p_1^-&p_2^-&p_3^-&p_4^-\\ \hline
    \text{tree-order positions}&2&1&4&3&5&7&6&8 \\ \hline
    \text{Block indices} &1&1&2&2&3&4&3&4
    \end{array}
    \]
    Note that the block indices of the positive leaves are nondecreasing, while for the negative leaves they are nondecreasing within each group
    with the same first block index. For the interval $I=[2,6]$, the pattern is
    $AMMMMMBB$ in tree order, but
    $MAMMMBMB$ in geometric order.
    The two blocks meeting the endpoints of $I$ are $B_1$ and
    $B_3$. Replacing their positions with wildcards yields
    $**MM*B*B$.
\end{example}

A \emph{run} is a maximal consecutive
sequence of identical symbols. The next lemma shows that our choice of labeling ensures that, even in geometric
order, we can work with templates having few runs and at most $2k$
wildcards. 

\begin{lemma}
    \label{lem:paired_order}
    Let $T$ be a trivalent tree with $n=2g$ leaves and a perfect
    matching of its leaves. For any $2\leq k\leq n$ and any internal edge $e$, the word $w_{I_e}$ can be obtained from a template
    in $\{A,M,B,*\}^n$ with at most $2k$ wildcards and at most $R=5\left(\left\lceil\frac{n}{k}\right\rceil+1\right)$ 
    runs. 
\end{lemma}

\begin{proof}
    For an internal edge $e$, the interval $I_e$ has at most two
    blocks containing its endpoints. Replace all letters in these
    blocks by $*$. This introduces at most $2k$ wildcards since each block has at most $k$ leaves. In
    tree order, the resulting template has the form $A\cdots A\;*\cdots *\;M \cdots M\;* \cdots *\;B\cdots B$.
    This template has at most five runs. 
    
    We now consider this word in the geometric order. Since we have replaced the letters in blocks containing the endpoints of $I_e$ with wildcards, all the letters within a block are the same. By our choice of labeling, the positive punctures see blocks in nondecreasing order: therefore among the positive punctures, in geometric order we also see a word of the form $A\cdots A\;*\cdots *\;M \cdots M\;* \cdots *\;B\cdots B$, with at most $5$ runs. Then, among the
    negative punctures, our lexicographic choice implies that the second block index $b$ is nondecreasing within each fixed
    first block index $a$. Each such group is consecutive in geometric order, and there are at most $\lceil n/k\rceil$ such groups, each with at most five
    runs. Thus the entire template therefore has at most $5(\lceil n/k \rceil+1)=R$
    runs. Replacing the wildcards by their original letters recovers
    $w_{I_e}$.
\end{proof}

This lemma shows that it suffices to use templates with
few runs, together with their possible wildcard
replacements, rather than all ternary words. Finally, balancing
the number of runs against the number of wildcards leads to choosing $k=\lceil\sqrt{g\log g}\rceil$, which yields the subexponential bound. 

\begin{proof}[Proof of \Cref{prop:bounds} (upper bound)]
\phantomsection
\label{proof:bounds_upper}
Fix a cut system $C$ and put $n=2g$. For $2\le k\le n$, let
$\mathcal T_{g,k}$ be the set of templates of length $n$ with
at most $R=5(\lceil n/k\rceil+1)$ runs and at most $2k$
wildcards. Let $W_{g,k}$ consist of all ternary words obtained by
replacing these wildcards with $A,M,B$. Define $\Gamma_{g,k}=C\cup\{\gamma(w):w\in W_{g,k}\}$, where the map $\gamma$ is the realization of a word as a curve on $S_{0,2g}$ described above. 
We claim that this family is universal. Indeed, for any pants-decomposition
type $P$, cutting along a cut system yields a trivalent
tree $T_P$ with $2g$ matched leaves. By
\Cref{lem:paired_order}, every internal edge word $w$ of $T_P$
belongs to $W_{g,k}$ under our choice of labeling. Furthermore, the corresponding curves realize the pants decomposition represented by the tree, i.e., the curves can be drawn disjoint on the sphere: this is immediate in the tree order, and stays true when permuting it to get the geometric order.
Adding $C$ and regluing the matched boundaries recovers the type of $P$.

Therefore we only need to count the number of four-symbol words of length $n$ with
exactly $r$ runs which is
       $4\cdot3^{r-1}\binom{n-1}{r-1}$: we choose $r-1$ of the $n-1$ gaps between letters for changes,
then choose the first symbol in four ways and each subsequent
run's symbol in three ways. It follows that the number of templates satisfies
\[
 |\mathcal T_{g,k}|
 \leq \sum_{r=1}^{R}
    4\cdot3^{r-1}\binom{n-1}{r-1}
 \leq 4R(3n)^R.\]
Each template contains at most $2k$ wildcards, hence generates
at most $3^{2k}$ ternary words. Different templates may generate
the same word, but this will only improve our estimate. Thus, we have
\[
 |\Gamma_{g,k}|\leq g+4R(3n)^R3^{2k},
\qquad
 \log|\Gamma_{g,k}|
 =O\!\left(\frac{g}{k}\log g+k+\log g\right).
\]
Taking $k=\lceil\sqrt{g\log g}\rceil$ yields $|\Gamma_{g,k}|
       \leq \exp\!\left(O(\sqrt{g\log g})\right)$,
as required.
\end{proof}

\section{Lower bounds for universal families and cut-system based universal families}
\label{sec:lower_bound}

Finally, we bound from below the size of universal families for pants decompositions.
\Cref{subsec:lower_bound_arbitrary} focuses on arbitrary families (\Cref{prop:bounds}), while \Cref{subsec:lower_bound_planarizing} gives a stronger bound for cut-system based families (\Cref{prop:lowerbound2}).
Both proofs rely on two combinatorial lemmas that we first present in \Cref{subsec:lower_bound_preliminaries}.

\subsection{Bounds on pants decompositions}
\label{subsec:lower_bound_preliminaries}

For $g\geq 2$, let $N_g$ denote the number of types of pants decompositions of $S_g$, the surface of genus $g$.
The first bound follows from a result of Bollob{\'a}s \cite{bollobas1982asymptotic}: $N_g \approx g^g$.
Equivalently,
\begin{equation}
    \label{eq:Bollobas}
    \log N_g  = g \log g + O(g).
\end{equation}

Next, let $P$ be a pants decomposition of $S_g$.
Recall that $P$ consists of $3g-3$ curves $\{\gamma_1,\dots,\gamma_{3g-3}\}$.
Moreover, the set $S_g\setminus P$ obtained by cutting $S_g$ along these curves is made of $2g-2$ connected components, each homeomorphic to a pair of pants.
For a parameter $k\geq 2$, we call \emph{$k$-coarsening} of $P$ a subset $\widetilde{P}\subset P$ such that \textbf{(1)}~each connected component of $S_g\setminus \widetilde{P}$ has genus zero and \textbf{(2)} is made of $2k-1$ original pairs of pants at most.

\begin{figure}[htbp]
    \centering
    \includegraphics[width=1\linewidth]{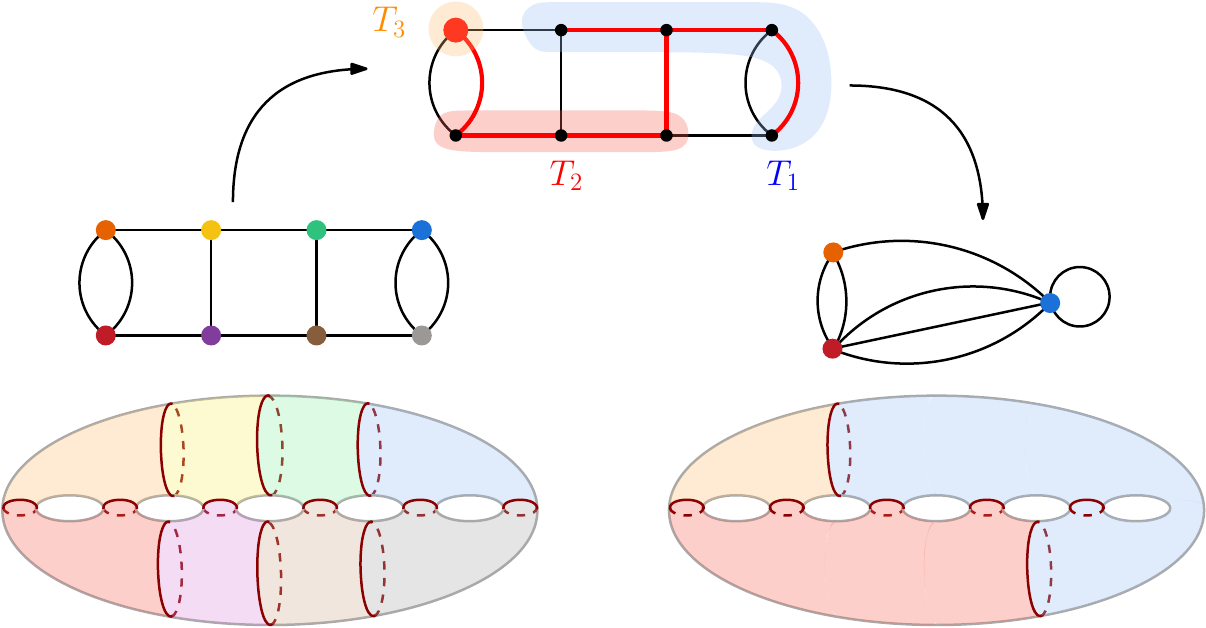}
    \caption{
        Removing curves from a pants decomposition $P$ produces a coarsening.
        Geometrically, it has the effect of merging components.
        Combinatorially, it contracts edges in the associated graph $G$.
        \Cref{lem:corseaning_existence} builds efficient coarsenings by \textbf{(1)} choosing a spanning tree $T$ of $G$, \textbf{(2)} partitioning the vertices of $T$ into subtrees $T_1,\dots,T_{\ell+1}$, and \textbf{(3)} removing the curves corresponding to their~edges.
    }
    \label{fig:coarsening}
\end{figure}

Geometrically, one obtains a coarsening by gluing adjacent components together while preserving the genus 0 condition; see \Cref{fig:coarsening}.

Coarsenings will give us a convenient way to count pants decompositions:

\begin{lemma}
    \label{lem:corseaning_count}
    Let $\widetilde{P}$ be a $k$-coarsening of a pants decomposition $P$ of $S_g$.
    Up to homeomorphism, there are at most $(4k)^{2g-2}$ pants decompositions $Q$ extending $\widetilde{P}$, i.e., such that~$\widetilde{P}\subset Q$.%
\end{lemma}

\begin{proof}
    Each component $A_1,\dots,A_\ell$ of $S_g\setminus \widetilde{P}$ is obtained by gluing $n_i$ pairs of pants, where $n_i\leq 2k-1$.
    Moreover, since $A_i$ has genus zero, it is a sphere with $n_i+2$ holes.
    Last, $n_1+\cdots+n_\ell = 2g-2$ since $P$ cuts $S_g$ into $2g-2$ pairs of pants.

    Now, every pants decomposition $Q$ in the statement is obtained by refining the components $A_1,\dots,A_\ell$.
    Refining $A_i$ into pairs of pants is encoded by a graph with $n_i+2$ labelled leaves (the boundary holes) and $n_i$ trivalent internal vertices (the pairs of pants).
    Moreover, this graph is a tree since $A_i$ has genus zero.

    By \cite[Lemma~2.1(ii)]{semple2004cyclic}, the number of such trees is $(2(n_i+2)-5)!! = (2n_i-1)!!$ where
    \[
        (2n_i-1)!!
        = \underbrace{(2n_i-1)}_{\leq 4k-3} (2n_i-3) (2n_i-5) \cdots 1
        \leq(4k)^{n_i}.
    \]
    We deduce that the number of refinements $Q$ is at most
    \[
        \prod_{i=1}^\ell (2n_i-1)!!
        \leq \prod_{i=1}^\ell (4k)^{n_i}
        =  (4k)^{\sum_{i=1}^\ell n_i}
        = (4k)^{2g-2}.
        \qedhere
    \]
\end{proof}

Crucially, any pants decomposition admits a $k$-coarsening with few~curves.%

\begin{lemma}
    \label{lem:corseaning_existence}
    Let $g\geq2$ and $k\geq2$.
    Every pants decomposition $P$ of $S_g$ admits a $k$-coarsening $\widetilde{P}$ such that $|\widetilde{P}| \leq g + (2g-2)/k$.
    Moreover, $\widetilde{P}$ can be chosen to contain any prescribed cut system $C\subset P$.
\end{lemma}

The proof consists in partitioning a spanning tree of the trivalent graph associated to $P$ into at most $(2g-2)/k+1$ subtrees having each at most $2k-1$ vertices. 

\begin{proof}
    Our construction is close to \cite[Lemma 2.5]{atkins2019extremal} but we count all vertices instead of leaves.

    Let $G$ be the trivalent graph associated with $P$; it has $2g-2$ vertices and $3g-3$ edges.
    Moreover, choose a spanning tree $T$; it has $2g-2$ vertices and $2g-3$ edges.
    If a cut system $C\subset P$ has been prescribed, then we choose $T$ as all edges in $P\setminus C$.
    Such a $T$ is indeed a tree since it is connected (by definition of a cut system) and has $|P| - |C| = (3g-3) - g = 2g - 3$  edges, exactly the number of vertices of $G$ minus one.

    Next, fix a root at any leaf of $T$.
    We partition $T$ into $\ell+1$ components $T_1,\dots,T_\ell,T_{\ell+1}$ where the last component has at most $k$ vertices and the others satisfy  $|V(T_i)| \in \{k,\dots,2k-1\}$ for $i=1,\dots,\ell$.
    To do so, we start from $T$ and choose a deepest vertex $v$ which is the root of a subtree $T_1$ with at least $k$ vertices.
    Note that $T_1$ cannot have more than $2k-1$ vertices, otherwise one of its (at most) two children would satisfy this property.
    We remove $T_1$ (and the edge above $v$) from $T$ and repeat the process, removing consecutive subtrees $T_2,\dots,T_\ell$.
    The process stops when there are less than $k$ vertices remaining.
    We denote this last component by $T_{\ell+1}$.
    Note that only $T_{\ell+1}$ can have fewer than $k$ vertices.
    See \Cref{fig:coarsening} for an illustration with $g=5$ and $k=3$.

    Since $T$ has $2g-2$ vertices and each component $T_1,\dots,T_\ell$ has at least $k$, we deduce that $\ell k \leq 2g-2$.
    Finally, we define the coarsening as $
        \widetilde{P} = P \setminus \big(E(T_1)\cup\dots\cup E(T_{\ell+1})\big).$
    In other words, $\widetilde{P}$ consists of all edges in $P \setminus T$ plus the $\ell$ edges connecting the components $T_1,\dots,T_{\ell+1}$ (those above the roots $v$ selected during the process).
    Thus, it has cardinality
    \[
        |\widetilde{P}| = 
        \underbrace{(3g-3)}_{|P|}
        - \underbrace{(2g-3)}_{|T|}
        + \ell
        \leq g + (2g-2)/k.
    \]

    To conclude, we must show that every connected component of $S_g\setminus \widetilde{P}$ is a sphere with a certain number of holes.
    To see this, we go back to $S_g\setminus P$, the surface obtained by cutting $S_g$ along all curves $\gamma\in P$.
    The coarsening has the effect of discarding all curves $\gamma$ in
    \[
        P\setminus\widetilde{P} = E(T_1)\cup\dots\cup E(T_{\ell+1}).
    \]
    Discarding such a curve corresponds to merging the two components that it bounds.
    In particular, discarding all curves corresponding to the edges of a tree $T_i$ amounts to merging pairs of pants along a tree, and this operation preserves genus zero.
    This proves the result.
\end{proof}

\subsection{Lower bound for arbitrary universal families}
\label{subsec:lower_bound_arbitrary}

Let $\Gamma$ be a universal family for pants decompositions of $S_g$.
We seek a lower bound on $|\Gamma|$.
A direct approach is to count the subsets of $\Gamma$ of size $3g-3$ (the size of a pants decomposition) and compare their number with the total number of types of pants decompositions of $S_g$ (estimated in~\Cref{eq:Bollobas}).
This is the strategy used in \cite{fuladi2025universal}.
However, it only yields the bound $|\Gamma| = \Omega(g^{4/3})$.
Here, we obtain a stronger bound by first passing to coarsenings with fewer curves (using \Cref{lem:corseaning_existence}) and then counting the corresponding subsets of $\Gamma$.
We then use \Cref{lem:corseaning_count} to extend each coarsening to a full pants decomposition.

\begin{proof}[Proof of \Cref{prop:bounds} (lower bound)]
    \phantomsection
    \label{proof:bounds_lower}

    By universality of $\Gamma$, each type has a representative $P\subset\Gamma$.
    Let $k\geq2$ be a parameter; we will choose it at the end of the proof.
    By \Cref{lem:corseaning_existence}, $P$ admits a $k$-coarsening $\widetilde{P}\subseteq P$ with at most $M$ curves, where 
    \begin{equation}
        \label{eq:proof_bounds_lower_M}
        M = \left\lfloor g+\frac{2g-2}{k}\right\rfloor.
    \end{equation}
    There are at most $\sum_{i=0}^{M}\binom{|\Gamma|}{i}$ possible choices for $\widetilde{P}$.
    Moreover, by \Cref{lem:corseaning_count}, each coarsening can be extended to at most $(4k)^{2g-2}$ types of pants decompositions.
    We deduce that
    \begin{equation*}
        N_g \leq (4k)^{2g-2}\sum_{i=0}^{M}\binom{|\Gamma|}{i},
    \end{equation*}
    where $N_g$ is the number of types of pants decompositions of $S_g$.
    Together with the classical inequality $\sum_{i=0}^{M}\binom{|\Gamma|}{i}\leq(e|\Gamma|/M)^M$, we get
    \[
        N_g \leq (4k)^{2g-2} \left(\frac{e|\Gamma|}{M}\right)^M.
    \]
    The logarithm of this expression reads
    \[
        \log N_g \leq (2g-2)\log(4k) +  M\log\left(\frac{e|\Gamma|}{M}\right).
    \]
    The last ingredient is the estimate $\log N_g  = g \log g + O(g)$ of \Cref{eq:Bollobas}.
    It yields
    \[
        g \log g + O(g) \leq (2g-2)\log(4k) +  M\log\left(\frac{e|\Gamma|}{M}\right).
    \]
    This expression is equivalent to
    \begin{equation}
        \label{eq:proof_bounds_lower_logN}
        \log |\Gamma|
        \geq \log M - 1+ \frac{g\log g-(2g-2)\log(4k)-O(g)}{M}.
    \end{equation}
    Now, choose the parameter $k = \lfloor\log g\rfloor$.
    The quantity $M$ of \Cref{eq:proof_bounds_lower_M} then satisfies $
        M= g + O(g/\log g).$
    Moreover, $\log(4k)=\log\log g+O(1)$.
    Substituting these two estimates into \Cref{eq:proof_bounds_lower_logN}~yields%
    \[
        \log |\Gamma|\geq2\log g-2\log\log g-O(1).
    \]
    To conclude, we exponentiate and obtain 
    $   |\Gamma|=\Omega(g^2/\log^2 g).$
        \qedhere
\end{proof}

\subsection{Lower bound for cut-system based universal families}
\label{subsec:lower_bound_planarizing}

For the proof of \Cref{prop:lowerbound2}, let $\Gamma$ be a cut-system based universal family of curves on $S_g$ with cut system $C\subset \Gamma$.
To obtain a lower bound on $|\Gamma|$, we follow the same strategy as \Cref{subsec:lower_bound_arbitrary}: we reduce each decomposition type $P$ into a $k$-coarsening $\widetilde{P}$, count their number, and extend them back to full decompositions. The novelty here is that the cut-system based property of $\Gamma$ allows us to reduce the number of coarsenings obtained this way.

\begin{proof}[Proof of \Cref{prop:lowerbound2}]
    \phantomsection
    \label{proof:lowerbound2}

    We follow the proof of \Cref{prop:bounds} on p.~\pageref{proof:bounds_lower}.
    First, we fix a parameter $\alpha>0$, to be chosen later, and define
    \[
        k = \left\lfloor\alpha\sqrt{g} \right\rfloor
        \qquad\text{and}\qquad
        M' = \left\lfloor\frac{2g-2}{k}\right\rfloor.
    \]
    By definition of $\Gamma$, every type of pants decomposition can be realized as a set $P$ satisfying $C \subset P \subset \Gamma$.    \Cref{lem:corseaning_existence} gives a $k$-coarsening $\widetilde{P}$ containing $C$ and consisting of at most $g+M'$ curves.
    Since the first $g$ curves are fixed, there are at most $\sum_{i=0}^{M'}\binom{|\Gamma|-g}{i}$ choices.
    Besides, by \Cref{lem:corseaning_count}, each such coarsening extends to at most $(4k)^{2g-2}$ types of pants decompositions.
    We obtain
    \begin{equation*}
        N_g
        \leq (4k)^{2g-2} \sum_{i=0}^{M'}\binom{|\Gamma|-g}{i}
    \end{equation*}
    where $N_g$ is the total number of types of pants decompositions.
    Together with the inequality 
    \[
        \sum_{i=0}^{M'}\binom{|\Gamma|-g}{i} 
        \leq \left(\frac{e(|\Gamma|-g)}{M'}\right)^{M'}
        \leq \left(\frac{e|\Gamma|}{M'}\right)^{M'},
    \]
    we get 
    \[
        N_g \leq (4k)^{2g-2} \left(\frac{e|\Gamma|}{M'}\right)^{M'}.
    \]
    Taking the logarithm of this expression yields
    \begin{equation}
        \label{eq:proof_lowerbound2_logNg}
        \log N_g - (2g-2) \log(4k) \leq M'\log \left(\frac{e|\Gamma|}{M'}\right).
    \end{equation}
    To conclude, we add two ingredients.
    First, the estimate for $\log N_g$ in \Cref{eq:Bollobas}.
    It gives
    \[
        \log N_g \geq g\log g - c g
    \]
    for a constant $c>0$ and sufficiently large $g$.
    Second, the choice of parameter $k = \lfloor\alpha\sqrt{g}\rfloor$~yields%
    \begin{align*}
        -(2g-2)\log(4k) 
        \geq - 2g \log(4k)
        &\geq - 2g\big((\log g)/2 + \log(4\alpha)\big)\\
        &\geq  -g \log g - 2g\log(4\alpha).
    \end{align*}
    Substituting these expressions and rearranging \Cref{eq:proof_lowerbound2_logNg} yields
    \begin{align*}
        M'\log \left(\frac{e|\Gamma|}{M'}\right) 
        &\geq \log N_g - (2g-2) \log(4k)\\
        &\geq \big(\underbracket{g\log g} - c g\big) +  \big(\underbracket{-g \log g} - 2g\log(4\alpha)\big) \\
        &= (- c - 2 \log(4\alpha)) g.
    \end{align*}
    We choose the parameter $\alpha$ sufficiently small so that $-c-2\log(4\alpha)\geq1$.
    In this case, we get
    \[
        M'\log\left(\frac{e|\Gamma|}{M'}\right)\geq g,
    \]
    which is equivalent to
    \[
        \log |\Gamma|
        \geq \frac{g}{M'}+\log M' -1 .
    \]
    Since $M' = \lfloor(2g-2)/k \rfloor = \Theta(\sqrt{g})$, we get that $\log |\Gamma| = \Omega(\sqrt{g})$, and we conclude that $|\Gamma| = 2^{\Omega(\sqrt{g})}$.
        \qedhere
\end{proof}


\bibliography{biblio}


\subparagraph{AI Statement}

The use of AI models, in particular ChatGPT 6.0 Astra, was instrumental in the development of this paper. First, the new lower and upper bounds (\cref{prop:bounds}) were obtained by this model with little supervision. This motivated the authors to try to make progress on Question~\ref{q:bounds_superpolynomial} based on the new insights. The authors came up with the idea of restricting the focus to $k$-systems, and with the main mechanism behind the proof of~\cref{th:main2}, i.e., the tension between needing many intersections to realize many pants decompositions and needing sufficiently few for the intersection graph to have enough independent sets. The details to make this mechanism work, and in particular the key~\cref{prop:entropy} and its information-theoretic proof, were found after discussions with ChatGPT 6.0 Astra. The writing of this article was fully done by the authors.

\end{document}

%% file: Pics/allowed_region2.pdf_tex
\begingroup%
  \makeatletter%
  \providecommand\color[2][]{%
    \errmessage{(Inkscape) Color is used for the text in Inkscape, but the package 'color.sty' is not loaded}%
    \renewcommand\color[2][]{}%
  }%
  \providecommand\transparent[1]{%
    \errmessage{(Inkscape) Transparency is used (non-zero) for the text in Inkscape, but the package 'transparent.sty' is not loaded}%
    \renewcommand\transparent[1]{}%
  }%
  \providecommand\rotatebox[2]{#2}%
  \newcommand*\fsize{\dimexpr\f@size pt\relax}%
  \newcommand*\lineheight[1]{\fontsize{\fsize}{#1\fsize}\selectfont}%
  \ifx\svgwidth\undefined%
    \setlength{\unitlength}{309.75bp}%
    \ifx\svgscale\undefined%
      \relax%
    \else%
      \setlength{\unitlength}{\unitlength * \real{\svgscale}}%
    \fi%
  \else%
    \setlength{\unitlength}{\svgwidth}%
  \fi%
  \global\let\svgwidth\undefined%
  \global\let\svgscale\undefined%
  \makeatother%
  \begin{picture}(1,0.78692494)%
    \lineheight{1}%
    \setlength\tabcolsep{0pt}%
    \put(0,0){\includegraphics[width=\unitlength,page=1]{allowed_region2.pdf}}%
    \put(0.31305659,0.5274135){\color[rgb]{0.87843137,0.51372549,0.65098039}\makebox(0,0)[lt]{\lineheight{1.60000002}\smash{\begin{tabular}[t]{l}$a_{1,2}$\end{tabular}}}}%
    \put(0.61075162,0.50516388){\color[rgb]{0.87843137,0.51372549,0.65098039}\makebox(0,0)[lt]{\lineheight{1.60000002}\smash{\begin{tabular}[t]{l}$a_{1,3}$\end{tabular}}}}%
    \put(0.41792691,0.1269491){\color[rgb]{0.87843137,0.51372549,0.65098039}\makebox(0,0)[lt]{\lineheight{1.60000002}\smash{\begin{tabular}[t]{l}$a_{2,3}$\end{tabular}}}}%
    \put(0.73931419,0.18298554){\color[rgb]{0.2,0.39215686,0.5372549}\makebox(0,0)[lt]{\lineheight{1.60000002}\smash{\begin{tabular}[t]{l}$c_3$\end{tabular}}}}%
    \put(0.1968156,0.18717509){\color[rgb]{0.2,0.39215686,0.5372549}\makebox(0,0)[lt]{\lineheight{1.60000002}\smash{\begin{tabular}[t]{l}$c_2$\end{tabular}}}}%
    \put(0.45602428,0.63154257){\color[rgb]{0.2,0.39215686,0.5372549}\makebox(0,0)[lt]{\lineheight{1.60000002}\smash{\begin{tabular}[t]{l}$c_1$\end{tabular}}}}%
  \end{picture}%
\endgroup%

%% file: Pics/coordinates2.pdf_tex
\begingroup%
  \makeatletter%
  \providecommand\color[2][]{%
    \errmessage{(Inkscape) Color is used for the text in Inkscape, but the package 'color.sty' is not loaded}%
    \renewcommand\color[2][]{}%
  }%
  \providecommand\transparent[1]{%
    \errmessage{(Inkscape) Transparency is used (non-zero) for the text in Inkscape, but the package 'transparent.sty' is not loaded}%
    \renewcommand\transparent[1]{}%
  }%
  \providecommand\rotatebox[2]{#2}%
  \newcommand*\fsize{\dimexpr\f@size pt\relax}%
  \newcommand*\lineheight[1]{\fontsize{\fsize}{#1\fsize}\selectfont}%
  \ifx\svgwidth\undefined%
    \setlength{\unitlength}{341.25bp}%
    \ifx\svgscale\undefined%
      \relax%
    \else%
      \setlength{\unitlength}{\unitlength * \real{\svgscale}}%
    \fi%
  \else%
    \setlength{\unitlength}{\svgwidth}%
  \fi%
  \global\let\svgwidth\undefined%
  \global\let\svgscale\undefined%
  \makeatother%
  \begin{picture}(1,0.42857143)%
    \lineheight{1}%
    \setlength\tabcolsep{0pt}%
    \put(0,0){\includegraphics[width=\unitlength,page=1]{coordinates2.pdf}}%
    \put(0.35828056,0.35665079){\color[rgb]{0.83137255,0.50980392,0.1372549}\makebox(0,0)[lt]{\lineheight{1000}\smash{\begin{tabular}[t]{l}$\gamma$\end{tabular}}}}%
    \put(0.31235425,0.35188324){\color[rgb]{0.83137255,0.50980392,0.1372549}\makebox(0,0)[lt]{\lineheight{1000}\smash{\begin{tabular}[t]{l}$\gamma_1$\end{tabular}}}}%
    \put(0.40212919,0.37020765){\color[rgb]{0.83137255,0.50980392,0.1372549}\makebox(0,0)[lt]{\lineheight{1000}\smash{\begin{tabular}[t]{l}$\gamma_2$\end{tabular}}}}%
    \put(0.32689987,0.10155448){\color[rgb]{0.94509804,0.35294118,0.16078431}\makebox(0,0)[lt]{\lineheight{1000}\smash{\begin{tabular}[t]{l}$a_{\gamma}$\end{tabular}}}}%
    \put(0.25925927,0.27954145){\color[rgb]{0,0,0}\makebox(0,0)[lt]{\lineheight{1000}\smash{\begin{tabular}[t]{l}$\delta$\end{tabular}}}}%
  \end{picture}%
\endgroup%

%% file: Pics/partitions.pdf_tex
\begingroup%
  \makeatletter%
  \providecommand\color[2][]{%
    \errmessage{(Inkscape) Color is used for the text in Inkscape, but the package 'color.sty' is not loaded}%
    \renewcommand\color[2][]{}%
  }%
  \providecommand\transparent[1]{%
    \errmessage{(Inkscape) Transparency is used (non-zero) for the text in Inkscape, but the package 'transparent.sty' is not loaded}%
    \renewcommand\transparent[1]{}%
  }%
  \providecommand\rotatebox[2]{#2}%
  \newcommand*\fsize{\dimexpr\f@size pt\relax}%
  \newcommand*\lineheight[1]{\fontsize{\fsize}{#1\fsize}\selectfont}%
  \ifx\svgwidth\undefined%
    \setlength{\unitlength}{943.14988504bp}%
    \ifx\svgscale\undefined%
      \relax%
    \else%
      \setlength{\unitlength}{\unitlength * \real{\svgscale}}%
    \fi%
  \else%
    \setlength{\unitlength}{\svgwidth}%
  \fi%
  \global\let\svgwidth\undefined%
  \global\let\svgscale\undefined%
  \makeatother%
  \begin{picture}(1,0.32898175)%
    \lineheight{1}%
    \setlength\tabcolsep{0pt}%
    \put(0,0){\includegraphics[width=\unitlength,page=1]{partitions.pdf}}%
    \put(0.02301746,0.07827218){\color[rgb]{0,0,0}\makebox(0,0)[lt]{\lineheight{5.0999999}\smash{\begin{tabular}[t]{l}$m_1=1$\end{tabular}}}}%
    \put(0.02951118,0.0442932){\color[rgb]{0,0,0}\makebox(0,0)[lt]{\lineheight{5.0999999}\smash{\begin{tabular}[t]{l}$t_1=1$\end{tabular}}}}%
    \put(0.2318256,0.07767496){\color[rgb]{0,0,0}\makebox(0,0)[lt]{\lineheight{5.0999999}\smash{\begin{tabular}[t]{l}$m_2=2$\end{tabular}}}}%
    \put(0.44936508,0.07767496){\color[rgb]{0,0,0}\makebox(0,0)[lt]{\lineheight{5.0999999}\smash{\begin{tabular}[t]{l} $m_3=4$ \end{tabular}}}}%
    \put(0.69742507,0.07832434){\color[rgb]{0,0,0}\makebox(0,0)[lt]{\lineheight{5.0999999}\smash{\begin{tabular}[t]{l}$m_4=0$\end{tabular}}}}%
    \put(0.83184493,0.0789737){\color[rgb]{0,0,0}\makebox(0,0)[lt]{\lineheight{5.0999999}\smash{\begin{tabular}[t]{l}$m_5=1$\end{tabular}}}}%
    \put(0.83963735,0.04403819){\color[rgb]{0,0,0}\makebox(0,0)[lt]{\lineheight{5.0999999}\smash{\begin{tabular}[t]{l}$t_5=1$\end{tabular}}}}%
    \put(0.70651617,0.04598632){\color[rgb]{0,0,0}\makebox(0,0)[lt]{\lineheight{5.0999999}\smash{\begin{tabular}[t]{l}$t_4=1$\end{tabular}}}}%
    \put(0.45715755,0.04468755){\color[rgb]{0,0,0}\makebox(0,0)[lt]{\lineheight{5.0999999}\smash{\begin{tabular}[t]{l}$t_3=0$\end{tabular}}}}%
    \put(0.23702062,0.04403817){\color[rgb]{0,0,0}\makebox(0,0)[lt]{\lineheight{5.0999999}\smash{\begin{tabular}[t]{l} $t_2=1$ \end{tabular}}}}%
    \put(0,0){\includegraphics[width=\unitlength,page=2]{partitions.pdf}}%
    \put(0.36825834,0.2619422){\color[rgb]{0,0,0}\makebox(0,0)[lt]{\lineheight{5.0999999}\smash{\begin{tabular}[t]{l}$L$\end{tabular}}}}%
    \put(0.42519604,0.2619422){\color[rgb]{0.14509804,0.21568627,0.67843137}\makebox(0,0)[lt]{\lineheight{5.0999999}\smash{\begin{tabular}[t]{l}$3g-3$\end{tabular}}}}%
    \put(0.55485205,0.26129283){\color[rgb]{0.62352941,0.1372549,0.1372549}\makebox(0,0)[lt]{\lineheight{5.0999999}\smash{\begin{tabular}[t]{l}$3g-3$\end{tabular}}}}%
    \put(0.39397215,0.2619422){\color[rgb]{0,0,0}\makebox(0,0)[lt]{\lineheight{5.0999999}\smash{\begin{tabular}[t]{l}$+$\end{tabular}}}}%
    \put(0.51816435,0.2619422){\color[rgb]{0,0,0}\makebox(0,0)[lt]{\lineheight{5.0999999}\smash{\begin{tabular}[t]{l}$+$\end{tabular}}}}%
  \end{picture}%
\endgroup%

%% file: Pics/previousbound2.pdf_tex
\begingroup%
  \makeatletter%
  \providecommand\color[2][]{%
    \errmessage{(Inkscape) Color is used for the text in Inkscape, but the package 'color.sty' is not loaded}%
    \renewcommand\color[2][]{}%
  }%
  \providecommand\transparent[1]{%
    \errmessage{(Inkscape) Transparency is used (non-zero) for the text in Inkscape, but the package 'transparent.sty' is not loaded}%
    \renewcommand\transparent[1]{}%
  }%
  \providecommand\rotatebox[2]{#2}%
  \newcommand*\fsize{\dimexpr\f@size pt\relax}%
  \newcommand*\lineheight[1]{\fontsize{\fsize}{#1\fsize}\selectfont}%
  \ifx\svgwidth\undefined%
    \setlength{\unitlength}{447.59999084bp}%
    \ifx\svgscale\undefined%
      \relax%
    \else%
      \setlength{\unitlength}{\unitlength * \real{\svgscale}}%
    \fi%
  \else%
    \setlength{\unitlength}{\svgwidth}%
  \fi%
  \global\let\svgwidth\undefined%
  \global\let\svgscale\undefined%
  \makeatother%
  \begin{picture}(1,0.64041558)%
    \lineheight{1}%
    \setlength\tabcolsep{0pt}%
    \put(0,0){\includegraphics[width=\unitlength,page=1]{previousbound2.pdf}}%
    \put(0.00564159,0.09259084){\makebox(0,0)[lt]{\lineheight{1.25}\smash{\begin{tabular}[t]{l}$1$\end{tabular}}}}%
    \put(0.12215382,0.09259067){\makebox(0,0)[lt]{\lineheight{1.25}\smash{\begin{tabular}[t]{l}$2$\end{tabular}}}}%
    \put(0.22619856,0.09235274){\makebox(0,0)[lt]{\lineheight{1.25}\smash{\begin{tabular}[t]{l}$3$\end{tabular}}}}%
    \put(0.06626894,0.09235274){\makebox(0,0)[lt]{\lineheight{1.25}\smash{\begin{tabular}[t]{l}$4$\end{tabular}}}}%
    \put(0.29053385,0.09235173){\makebox(0,0)[lt]{\lineheight{1.25}\smash{\begin{tabular}[t]{l}$5$\end{tabular}}}}%
    \put(0.1801498,0.09259067){\makebox(0,0)[lt]{\lineheight{1.25}\smash{\begin{tabular}[t]{l}$6$\end{tabular}}}}%
    \put(0.41190986,0.12131604){\makebox(0,0)[lt]{\lineheight{1.25}\smash{\begin{tabular}[t]{l}$1$\end{tabular}}}}%
    \put(0.49347018,0.12148427){\makebox(0,0)[lt]{\lineheight{1.25}\smash{\begin{tabular}[t]{l}$2$\end{tabular}}}}%
    \put(0.57608161,0.12222757){\makebox(0,0)[lt]{\lineheight{1.25}\smash{\begin{tabular}[t]{l}$3$\end{tabular}}}}%
    \put(0.65845494,0.12124634){\makebox(0,0)[lt]{\lineheight{1.25}\smash{\begin{tabular}[t]{l}$4$\end{tabular}}}}%
    \put(0.74082827,0.12182107){\makebox(0,0)[lt]{\lineheight{1.25}\smash{\begin{tabular}[t]{l}$5$\end{tabular}}}}%
    \put(0.82688859,0.12182107){\makebox(0,0)[lt]{\lineheight{1.25}\smash{\begin{tabular}[t]{l}$6$\end{tabular}}}}%
    \put(0.15158244,0.46262872){\makebox(0,0)[lt]{\lineheight{1.25}\smash{\begin{tabular}[t]{l}$r$\end{tabular}}}}%
    \put(0.07760171,0.50652935){\makebox(0,0)[lt]{\lineheight{1.25}\smash{\begin{tabular}[t]{l}$x$\end{tabular}}}}%
    \put(0.21810674,0.50652935){\makebox(0,0)[lt]{\lineheight{1.25}\smash{\begin{tabular}[t]{l}$y$\end{tabular}}}}%
    \put(0.15076944,0.35694205){\makebox(0,0)[lt]{\lineheight{1.25}\smash{\begin{tabular}[t]{l}$z$\end{tabular}}}}%
    \put(0.15967494,0.24197925){\makebox(0,0)[lt]{\lineheight{1.25}\smash{\begin{tabular}[t]{l}$r$\end{tabular}}}}%
    \put(0.09684769,0.15061732){\makebox(0,0)[lt]{\lineheight{1.25}\smash{\begin{tabular}[t]{l}$x$\end{tabular}}}}%
    \put(0.17417577,0.15061665){\makebox(0,0)[lt]{\lineheight{1.25}\smash{\begin{tabular}[t]{l}$y$\end{tabular}}}}%
    \put(0.25758915,0.15061698){\makebox(0,0)[lt]{\lineheight{1.25}\smash{\begin{tabular}[t]{l}$z$\end{tabular}}}}%
    \put(0,0){\includegraphics[width=\unitlength,page=2]{previousbound2.pdf}}%
  \end{picture}%
\endgroup%

%% file: Pics/boundaries2.pdf_tex
\begingroup%
  \makeatletter%
  \providecommand\color[2][]{%
    \errmessage{(Inkscape) Color is used for the text in Inkscape, but the package 'color.sty' is not loaded}%
    \renewcommand\color[2][]{}%
  }%
  \providecommand\transparent[1]{%
    \errmessage{(Inkscape) Transparency is used (non-zero) for the text in Inkscape, but the package 'transparent.sty' is not loaded}%
    \renewcommand\transparent[1]{}%
  }%
  \providecommand\rotatebox[2]{#2}%
  \newcommand*\fsize{\dimexpr\f@size pt\relax}%
  \newcommand*\lineheight[1]{\fontsize{\fsize}{#1\fsize}\selectfont}%
  \ifx\svgwidth\undefined%
    \setlength{\unitlength}{463.28997803bp}%
    \ifx\svgscale\undefined%
      \relax%
    \else%
      \setlength{\unitlength}{\unitlength * \real{\svgscale}}%
    \fi%
  \else%
    \setlength{\unitlength}{\svgwidth}%
  \fi%
  \global\let\svgwidth\undefined%
  \global\let\svgscale\undefined%
  \makeatother%
  \begin{picture}(1,0.3642751)%
    \lineheight{1}%
    \setlength\tabcolsep{0pt}%
    \put(0,0){\includegraphics[width=\unitlength,page=1]{boundaries2.pdf}}%
    \put(0.0148321,0.07397156){\color[rgb]{0,0,0}\makebox(0,0)[lt]{\lineheight{1000}\smash{\begin{tabular}[t]{l}1\end{tabular}}}}%
    \put(0.07390802,0.07578929){\color[rgb]{0,0,0}\makebox(0,0)[lt]{\lineheight{1000}\smash{\begin{tabular}[t]{l}2\end{tabular}}}}%
    \put(0.13298395,0.07578929){\color[rgb]{0,0,0}\makebox(0,0)[lt]{\lineheight{1000}\smash{\begin{tabular}[t]{l}3\end{tabular}}}}%
    \put(0.18933331,0.07578929){\color[rgb]{0,0,0}\makebox(0,0)[lt]{\lineheight{1000}\smash{\begin{tabular}[t]{l}4\end{tabular}}}}%
    \put(0.24931808,0.07578929){\color[rgb]{0,0,0}\makebox(0,0)[lt]{\lineheight{1000}\smash{\begin{tabular}[t]{l}5\end{tabular}}}}%
    \put(0.30748517,0.07669814){\color[rgb]{0,0,0}\makebox(0,0)[lt]{\lineheight{1000}\smash{\begin{tabular}[t]{l}6\end{tabular}}}}%
    \put(0.36383454,0.07578929){\color[rgb]{0,0,0}\makebox(0,0)[lt]{\lineheight{1000}\smash{\begin{tabular}[t]{l}7\end{tabular}}}}%
    \put(0.42563699,0.07488044){\color[rgb]{0,0,0}\makebox(0,0)[lt]{\lineheight{1000}\smash{\begin{tabular}[t]{l}8\end{tabular}}}}%
    \put(0.01263384,0.11208084){\color[rgb]{0.91372549,0.58431373,0.30588235}\makebox(0,0)[lt]{\lineheight{1000}\smash{\begin{tabular}[t]{l}$B_1$\end{tabular}}}}%
    \put(0.12941708,0.10977172){\color[rgb]{0.91372549,0.58431373,0.30588235}\makebox(0,0)[lt]{\lineheight{1000}\smash{\begin{tabular}[t]{l}$B_2$\end{tabular}}}}%
    \put(0.25720828,0.10985553){\color[rgb]{0.91372549,0.58431373,0.30588235}\makebox(0,0)[lt]{\lineheight{1000}\smash{\begin{tabular}[t]{l}$B_3$\end{tabular}}}}%
    \put(0.3816022,0.11102079){\color[rgb]{0.91372549,0.58431373,0.30588235}\makebox(0,0)[lt]{\lineheight{1000}\smash{\begin{tabular}[t]{l}$B_4$\end{tabular}}}}%
    \put(0.55228055,0.09097741){\color[rgb]{0,0.68235294,0.9372549}\makebox(0,0)[lt]{\lineheight{1000}\smash{\begin{tabular}[t]{l}$p_1^+$\end{tabular}}}}%
    \put(0.78913129,0.09101644){\color[rgb]{0,0.68235294,0.9372549}\makebox(0,0)[lt]{\lineheight{1000}\smash{\begin{tabular}[t]{l}$p_1^-$\end{tabular}}}}%
    \put(0.61233411,0.0930018){\color[rgb]{0.74509804,0.11764706,0.17647059}\makebox(0,0)[lt]{\lineheight{1000}\smash{\begin{tabular}[t]{l}$p_2^+$\end{tabular}}}}%
    \put(0.84604758,0.09317602){\color[rgb]{0.74509804,0.11764706,0.17647059}\makebox(0,0)[lt]{\lineheight{1000}\smash{\begin{tabular}[t]{l}$p_2^-$\end{tabular}}}}%
    \put(0.72522015,0.0939419){\color[rgb]{0,0.65098039,0.31764706}\makebox(0,0)[lt]{\lineheight{1000}\smash{\begin{tabular}[t]{l}$p_4^+$\end{tabular}}}}%
    \put(0.96410909,0.09371837){\color[rgb]{0,0.65098039,0.31764706}\makebox(0,0)[lt]{\lineheight{1000}\smash{\begin{tabular}[t]{l}$p_4^-$\end{tabular}}}}%
    \put(0.67172228,0.09283417){\color[rgb]{0,0,0}\makebox(0,0)[lt]{\lineheight{1000}\smash{\begin{tabular}[t]{l}$p_3^+$\end{tabular}}}}%
    \put(0.9004905,0.09436921){\color[rgb]{0,0,0}\makebox(0,0)[lt]{\lineheight{1000}\smash{\begin{tabular}[t]{l}$p_3^-$\end{tabular}}}}%
    \put(0.56534285,0.15196089){\color[rgb]{0,0,0}\makebox(0,0)[lt]{\lineheight{1000}\smash{\begin{tabular}[t]{l}2\end{tabular}}}}%
    \put(0.7968464,0.15454939){\color[rgb]{0,0,0}\makebox(0,0)[lt]{\lineheight{1000}\smash{\begin{tabular}[t]{l}5\end{tabular}}}}%
    \put(0.62282545,0.15280646){\color[rgb]{0,0,0}\makebox(0,0)[lt]{\lineheight{1000}\smash{\begin{tabular}[t]{l}1\end{tabular}}}}%
    \put(0.74015772,0.15395116){\color[rgb]{0,0,0}\makebox(0,0)[lt]{\lineheight{1000}\smash{\begin{tabular}[t]{l}3\end{tabular}}}}%
    \put(0.68090628,0.15337882){\color[rgb]{0,0,0}\makebox(0,0)[lt]{\lineheight{1000}\smash{\begin{tabular}[t]{l}4\end{tabular}}}}%
    \put(0.91382771,0.15362619){\color[rgb]{0,0,0}\makebox(0,0)[lt]{\lineheight{1000}\smash{\begin{tabular}[t]{l}6\end{tabular}}}}%
    \put(0.85808812,0.15454939){\color[rgb]{0,0,0}\makebox(0,0)[lt]{\lineheight{1000}\smash{\begin{tabular}[t]{l}7\end{tabular}}}}%
    \put(0.97512115,0.15367794){\color[rgb]{0,0,0}\makebox(0,0)[lt]{\lineheight{1000}\smash{\begin{tabular}[t]{l}8\end{tabular}}}}%
    \put(0.22335025,0.29828525){\color[rgb]{0,0,0}\makebox(0,0)[lt]{\lineheight{1000}\smash{\begin{tabular}[t]{l}$e$\end{tabular}}}}%
    \put(0,0){\includegraphics[width=\unitlength,page=2]{boundaries2.pdf}}%
  \end{picture}%
\endgroup%